\documentclass[10pt,twoside]{article}
\usepackage[T1]{fontenc}
\usepackage{textcomp}
\usepackage{mathrsfs}
\usepackage{amsmath}
\usepackage{amssymb}
\usepackage{fancyhdr}
\usepackage{latexsym}
\usepackage{bbding}
\usepackage{mathrsfs}
\usepackage{wasysym}
\usepackage{cite}
\usepackage{multicol,graphics}
\usepackage{xcolor}

\RequirePackage{times}

\def\XXint#1#2#3{{\setbox0=\hbox{$#1{#2#3}{\int}$ }
\vcenter{\hbox{$#2#3$ }}\kern-.6\wd0}}

\newtheorem{theorem}{Theorem}[section]
\newtheorem{lemma}[theorem]{Lemma}

\newtheorem{definition}[theorem]{Definition}
\newtheorem{remark}[theorem]{Remark}
\newtheorem{proposition}[theorem]{Proposition}
\numberwithin{equation}{section}
\newenvironment{proof}[1][Proof]{\noindent\textbf{#1.} }{\hfill $\Box$}

\allowdisplaybreaks[4]
\makeatletter
\begin{document}
\title{Blow-up criteria in anisotropic Lebesgue spaces for the three-dimensional incompressible Navier--Stokes--Landau--Lifshitz system with Dzyaloshinskii--Moriya interaction and $V$-flow}
\author{Hongyu Lu\footnote{Email addresses: hongyulu2001@163.com, jihzhao@163.com.}, Jihong Zhao\\
[0.2cm] {\small School of Mathematics and Information Science, Baoji University of Arts and Sciences,}\\
[0.2cm] {\small  Baoji, Shaanxi 721013,  China}}
\date{\today}
\maketitle

\begin{abstract}
In this paper, we establish three pressure-dependent blow-up criteria for local strong solutions to the three-dimensional incompressible Navier--Stokes--Landau--Lifshitz system with Dzyaloshinskii--Moriya interaction and $V$-flow. These criteria are formulated in terms of the pressure, its gradient, or a single directional derivative of the pressure in anisotropic Lebesgue spaces, together with appropriate norms of the magnetization gradient. Let $T_{*}$ be the maximal existence time of a local strong solution $(u,d)$. We prove that if $T_{*}<+\infty$, then the following blow-up criteria hold:
\begin{equation*}
\int_{0}^{T_{*}}\left(
\Bigl\|\bigl\|\|P(\cdot,t)\|_{L^{p}_{x_1}}\bigr\|_{L^{q}_{x_2}}\Bigr\|_{L^{r}_{x_3}}^{\kappa}
+\|\nabla d(\cdot,t)\|_{\dot {B}^0_{\infty,\infty}}^2
\right)\,dt=\infty,
\end{equation*}
with $\frac{2}{\kappa}+\frac{1}{p}+\frac{1}{q}+\frac{1}{r}=2$, $2\leq p,q,r\leq\infty$, $1-\bigl(\frac{1}{p}+\frac{1}{q}+\frac{1}{r}\bigr)\ge0$; or
\begin{equation*}
\int_{0}^{T_{*}}\left(
\Bigl\|\bigl\|\|\nabla P(\cdot,t)\|_{L^{p}_{x_1}}\bigr\|_{L^{q}_{x_2}}\Bigr\|_{L^{r}_{x_3}}^{\kappa}
+\|\nabla d(\cdot,t)\|_{\dot {B}^0_{\infty,\infty}}^2
\right)\,dt=\infty,
\end{equation*}
with $\frac{2}{\kappa}+\frac{1}{p}+\frac{1}{q}+\frac{1}{r}=3$, $1\leq p,q,r\leq\infty$, $1-\bigl(\frac{1}{2p}+\frac{1}{2q}+\frac{1}{2r}\bigr)\ge0$; or
\begin{equation*}
\int_{0}^{T_{*}} \left(
\Bigl\|\bigl\|\partial_3P(\cdot,t)\bigr\|_{L^{\gamma}_{x_3}}\Bigr\|_{L^{\alpha}_{x_1x_2}}^{\kappa}
+ \|\nabla d(\cdot,t)\|_{\dot {B}^0_{\infty,\infty}}^2
+ \|\nabla d(\cdot,t)\|_{L^4}^4
\right)\,dt=\infty,
\end{equation*}
with $\frac{2}{\kappa}+\frac{1}{\gamma}+\frac{2}{\alpha}=k\in[2,3)$, $\frac{3}{k}\leq\gamma\leq\alpha<\frac{1}{k-2}$.
Furthermore, we establish logarithmic refinements of these criteria, including the endpoint case of the criterion involving a single directional derivative of the pressure. The proofs rely on anisotropic interpolation inequalities and a coupled energy estimate for the velocity and magnetization fields.
\end{abstract}

\smallskip


\section{INTRODUCTION}
In this paper, we consider the three-dimensional incompressible
Navier--Stokes--Landau--Lifshitz (NSLL) system with
Dzyaloshinskii--Moriya (D-M) interaction and a $V$-flow term:
\begin{equation}\label{NSLL}
\begin{cases}
\partial_t u\ + u \cdot \nabla u + \nabla P = \nu \Delta u - \lambda \nabla \cdot (\nabla d \odot  \nabla d),\\
\nabla \cdot u = 0,\\
\partial_t d + u \cdot \nabla d + \alpha_0 d \times (\Delta_V d + \nabla \times d) + \beta_0 d \times (d \times (\Delta_V d + \nabla \times d)) = d \times f,
\end{cases}
\end{equation}
subject to the initial conditions
\begin{align}\label{initial behaviors}
u|_{t=0} = u_0(x), \ \ \ d|_{t=0}=d_0(x), \ \ \ \  |d_0(x)| = 1,
\end{align}
and the far-field conditions
\begin{align}\label{far field behaviors}
u \to 0, \ \ \ d \to \bar{d} \ \ \  \text{as} \ \ \  |x| \to \infty.
\end{align}
Here $u$ and $P$ denote the velocity field and the pressure, respectively, while $d :\mathbb{R}^3\times\mathbb{R}_+\rightarrow \mathbb{S}^2$ denotes the magnetization field satisfying the unit-length constraint $|d| = 1$. The prescribed vector field $V=V(x)$ is assumed to be smooth and time-independent. The $V$-Laplacian is defined by
\begin{equation*}
\Delta_V d = \Delta d + \nabla_V d = \Delta d + V \cdot \nabla d.
\end{equation*}
The term $d \times (\nabla \times d)$ represents the D-M interaction. The supercritical coupling term $\nabla \cdot (\nabla d \odot  \nabla d)$ can be rewritten as
\begin{align}\label{super-critical term}
\nabla \cdot (\nabla d \odot \nabla d)= \Delta d \cdot \nabla d+\frac{1}{2}\nabla \left(|\nabla d|^2 \right).
\end{align}
The positive constants $\nu$ and $ \lambda$ denote the shear viscosity and the fluid-magnetization coupling coefficient, respectively. The coefficients $\alpha_0>0$ and $\beta_0\ge0$ govern the precessional and damping contributions in the Landau--Lifshitz dynamics. The vector $\bar{d}$ is a fixed unit vector.
\smallbreak

System \eqref{NSLL} couples the incompressible Navier--Stokes equations with the Landau--Lifshitz--Gilbert (LLG) equations. The D-M interaction arises in magnetic materials lacking inversion symmetry and plays an important role in the formation and stabilization of chiral magnetic structures, including skyrmions \cite{KMV19,KP15}. The $V$-flow term describes the advection of the magnetization by a prescribed drift field. The nonlinear coupling between the velocity and magnetization fields gives rise to additional analytical difficulties in three spatial dimensions, where the regularity problem is closely related to those for the Navier--Stokes equations and the harmonic map heat flow.  Our aim is to establish blow-up criteria for local strong solutions in the presence of the D-M interaction and the prescribed $V$-flow.
\smallbreak

The Landau--Lifshitz equation was introduced by Landau and Lifshitz  \cite{LL35}  and subsequently
reformulated by Gilbert \cite{G55}. The mathematical theory of the LLG equation and its coupled
fluid models has been extensively developed, see, for example, \cite{V85,GH93,CDG98,M12,WG24,QCW25,CQ26} and the references
therein.
\smallbreak

We observe that if the magnetization field $d\equiv\bar{d}$ and $f=0$, then system \eqref{NSLL} reduces to the three-dimensional incompressible Navier--Stokes (NS) equations:
\begin{equation}\label{NS}
\begin{cases}
\partial_t u + u \cdot \nabla u - \nu\Delta u + \nabla P = 0,\\
\nabla \cdot u = 0,\\
u|_{t=0}=u_0.
\end{cases}
\end{equation}
The global regularity problem for the three-dimensional Navier--Stokes equations remains open; see \cite{L34,L02} for the classical theory. The Prodi--Serrin criterion \cite{P59,Serrin62} asserts that a solution remains regular provided that
\begin{equation*}
\int_0^T\|u(t)\|_{L^p}^q\,dt<\infty \quad \text{with} \quad \frac{2}{q} + \frac{3}{p} \leq 1 \quad \text{and} \quad 3<p\leq\infty.
\end{equation*}
This criterion has been refined in several directions; see \cite{G86,S07,ESS03}. For the Euler equations, the celebrated result of Beale, Kato, and Majda \cite{BKM84} shows that finite-time blow-up at $T_{*}$ necessarily implies
\begin{equation*}
\int_0^{T_{*}}\|\omega(\cdot,t)\|_{L^\infty}\,dt = \infty,
\end{equation*}
where $\omega=\nabla\times u$ is the vorticity. This criterion also holds for the Navier--Stokes equations \eqref{NS} and was subsequently refined by Kozono and Taniuchi \cite{KT00} and Kozono, Ogawa, and Taniuchi \cite{KOT02}, who established the following two criteria:
\begin{equation*}
\int_0^{T_{*}}\|\omega(\cdot,t)\|_{\mathrm{BMO}}\,dt=\infty, \qquad \int_0^{T_{*}}\|\omega(\cdot,t)\|_{\dot {B}^0_{\infty,\infty}}\,dt=\infty,
\end{equation*}
where $\mathrm{BMO}$  denotes the space of functions of bounded mean oscillation and $\dot {B}^0_{\infty,\infty}(\mathbb {R}^3)$ denotes the homogeneous Besov space.
\smallbreak

If the D-M interaction and the $V$-flow term are omitted, the resulting system is structurally closely related to the following three-dimensional incompressible nematic liquid-crystal flow:
\begin{equation}\label{flows of liquid crystals}
\begin{cases}
\partial_t u + (u \cdot \nabla) u - \nu \Delta u + \nabla P = -\lambda \nabla \cdot (\nabla d \odot \nabla d), \\
\nabla \cdot u = 0, \\
\partial_t d + (u \cdot \nabla) d = \gamma (\Delta d + |\nabla d|^2 d), \\
(u, d)|_{t=0} = (u_0, d_0).
\end{cases}
\end{equation}
Liquid crystals exhibit properties intermediate between those of conventional liquids and crystalline solids. Among the various liquid-crystal phases, the nematic phase is one of the most extensively studied. The hydrodynamic theory was developed by Ericksen and Leslie; see \cite{E62,L79}. The simplified system \eqref{flows of liquid crystals} was introduced by Lin \cite{L89}. As in the case of the three-dimensional Navier--Stokes equations, the global regularity of general smooth solutions remains an open problem. Motivated by the BKM-type criterion, Huang and Wang \cite{HW12} established the following blow-up criterion:
\begin{equation*}
\int_0^{T_{*}} \bigl(\|\omega\|_{L^\infty} + \|\nabla d\|_{L^\infty}^2\bigr)\,dt = \infty.
\end{equation*}
Liu and Zhao \cite{LZ14} later established logarithmically improved blow-up criteria for the nematic liquid-crystal flows. Liu \cite{L15} established pressure-dependent regularity criteria for nematic liquid-crystal flows. In particular, finite-time blow-up implies the divergence of the following space-time quantities:
\begin{equation*}
\int_{0}^{T_{*}} \bigl(\|P\|_{L^p}^q + \|\nabla d\|_{L^4}^8\bigr)\,dt = \infty, \quad \frac{3}{p}+\frac{2}{q}\leq 2, \quad \frac{3}{2}<p\leq\infty,
\end{equation*}
and
\begin{equation*}
\int_{0}^{T_{*}} \bigl(\|\nabla P\|_{L^p}^q + \|\nabla d\|_{L^4}^8\bigr)\,dt = \infty, \quad \frac{3}{p}+\frac{2}{q}\leq 3, \quad 1<p\leq\infty.
\end{equation*}
Recently, Liu and Wang \cite{LW18} generalized the above isotropic pressure criteria to anisotropic Lebesgue spaces. More precisely, they showed that if $T_{*}<\infty$, then
\begin{equation}\label{LW18 criterion 1}
\int_{0}^{T_{*}} \left(
\Bigl\|\bigl\|\|P(\cdot,t)\|_{L^{p}_{x_1}}\bigr\|_{L^{q}_{x_2}}\Bigr\|_{L^{r}_{x_3}}^{\kappa}
+ \|\nabla d\|_{L^4}^8
\right)\,dt=\infty,
\end{equation}
with
$\frac{2}{\kappa}+\frac{1}{p}+\frac{1}{q}+\frac{1}{r}=2$, $2\leq p,q,r\leq\infty$, $1-\bigl(\frac{1}{p}+\frac{1}{q}+\frac{1}{r}\bigr)\ge0$; or
\begin{equation}\label{LW18 criterion 2}
\int_{0}^{T_{*}} \left(
\Bigl\|\bigl\|\|\nabla P(\cdot,t)\|_{L^{p}_{x_1}}\bigr\|_{L^{q}_{x_2}}\Bigr\|_{L^{r}_{x_3}}^{\kappa}
+ \|\nabla d\|_{L^4}^8
\right)\,dt=\infty,
\end{equation}
with
$\frac{2}{\kappa}+\frac{1}{p}+\frac{1}{q}+\frac{1}{r}=3$, $1\leq p,q,r\leq\infty$, $1-\bigl(\frac{1}{2p}+\frac{1}{2q}+\frac{1}{2r}\bigr)\ge0$; or
\begin{equation}\label{LW18 criterion 3}
\int_{0}^{T_{*}} \left(
\Bigl\|\bigl\|\partial_3P(\cdot,t)\bigr\|_{L^{\gamma}_{x_3}}\Bigr\|_{L^{\alpha}_{x_1x_2}}^{\kappa}
+ \|\nabla d\|_{L^4}^8
\right)\,dt=\infty,
\end{equation}
with $\frac{2}{\kappa}+\frac{1}{\gamma}+\frac{2}{\alpha}=k\in[2,3)$, $\frac{3}{k}\leq\gamma\leq\alpha<\frac{1}{k-2}$.
Anisotropic Lebesgue spaces allow for different integrability exponents in different spatial directions, thereby providing a more flexible framework for characterizing the directional regularity of the pressure. We refer the reader to \cite{LY20,YW17,ZLL15,WMW22} for further results in this direction and the references therein.
\smallbreak

The study of system \eqref{NSLL}--\eqref{far field behaviors} was initiated by Fan, Gao, and Guo \cite{FGG10}, who obtained several continuation criteria in multiplier and Besov spaces. Their continuation criteria include conditions of the following form
\begin{equation*}
u\in L^{\frac{2}{1-r}}(0,T; \dot{\mathbb{X}}_r),\quad r\in(0,1),\quad
\nabla d\in L^2(0,T; \dot{B}^0_{\infty,\infty}),
\end{equation*}
where $\dot{\mathbb{X}}_r$ denotes the multiplier space; or
\begin{equation*}
(u,\nabla d)\in L^2(0,T; \dot{B}^0_{\infty,\infty}), \quad (\omega,\Delta d)\in L^1(0,T; \dot{B}^0_{\infty,\infty}).
\end{equation*}
In two dimensions, Qiu and Wang \cite{QW23,QW25} established Serrin-type criteria under weaker assumptions than those of \cite{FGG10}. In three dimensions, Qiu, Deng, and Wang \cite{QDW25} established Serrin-type blow-up criteria for the NSLL system with the D-M interaction and $V$-flow; more precisely, if $T_{*}<+\infty$, then
\begin{equation*}
\lim_{T\to T_{*}} \left( \|u\|_{L^{k_1}(0,T;L^{\ell_1})} + \|\nabla d\|_{L^{k_2}(0,T;L^{\ell_2})} \right) = \infty, \qquad \frac{2}{k_i}+\frac{3}{\ell_i}\leq 1, \ i=1,2,
\end{equation*}
or
\begin{equation*}
\lim_{T\to T_{*}} \left( \|\nabla u\|_{L^{k_1}(0,T;\dot {B}^{-\ell_1}_{\infty,\infty})} + \|\nabla^2 d\|_{L^{k_2}(0,T;\dot {B}^{-\ell_2}_{\infty,\infty})} \right) = \infty, \qquad \frac{1}{k_i}+\frac{\ell_i}{2}\leq 1, \ i=1,2.
\end{equation*}
\smallbreak

Recent work has also focused on partial velocity components and anisotropic regularity criteria. In \cite{LZ261,LZ262}, the present authors obtained criteria involving the horizontal velocity gradient and the magnetization gradient:
\begin{equation*}
\int_0^{T_{*}} \left( \|\nabla_h u^h\|_{\dot {B}^0_{p,\frac{2p}{3}}}^q + \|\nabla d\|_{\dot {B}^0_{\infty,\infty}}^2 \right) dt = \infty, \qquad \frac{3}{p}+\frac{2}{q}=2, \ \frac{3}{2}<p\leq\infty,
\end{equation*}
where $\nabla_h=(\partial_1,\partial_2)$ and $u^h=(u^1,u^2)$ denote the horizontal gradient and the horizontal velocity components, respectively; and
\begin{equation*}
\int_0^{T_{*}} \frac{\|\nabla_h u^h\|_{\dot {B}^{0}_{\infty,\infty}} + \|\nabla d\|^{2}_{\dot {B}^{0}_{\infty,\infty}}}{\sqrt{1 + \log(1 + \|\nabla u\|_{\dot {B}^{0}_{\infty,\infty}} + \|\nabla d\|_{\dot {B}^{0}_{\infty,\infty}})}} \,dt = \infty.
\end{equation*}
\smallbreak

More recently, Qiu, Deng, and Wang \cite{QDW26} established pressure-dependent regularity criteria in isotropic Lebesgue and Besov spaces for the NSLL system without the D-M interaction or the $V$-flow term. They proved that the weak solution remains regular on $(0,T]$ provided that
\begin{equation*}
\int_0^{T_{*}} \bigl( \|P\|^{\beta}_{L^\alpha} + \|\nabla d\|^{8}_{L^4} \bigr)\,dt < \infty, \qquad \frac{3}{\alpha}+\frac{2}{\beta}\leq 2, \ \frac{3}{2}<\alpha\leq\infty,
\end{equation*}
or
\begin{equation*}
\int_0^{T_{*}} \bigl( \|\nabla P\|^{\beta}_{L^\alpha} + \|\nabla d\|^{8}_{L^4} \bigr)\,dt < \infty, \qquad \frac{3}{\alpha}+\frac{2}{\beta}\leq 3, \ 1<\alpha\leq\infty,
\end{equation*}
or
\begin{equation*}
\int_0^{T_{*}} \bigl( \|P\|^{p}_{\dot {B}^{-r}_{\infty,\infty}} + \|\nabla^2 d\|^{2}_{\dot {B}^{-1}_{\infty,\infty}} \bigr)\,dt < \infty, \qquad p\ge \frac{2}{2-r}, \ -2<r\leq 1,
\end{equation*}
where in the last criterion $\nabla^2 d\in\dot {B}^{-1}_{\infty,\infty}$ is equivalent to $\nabla d\in\dot {B}^{0}_{\infty,\infty}$. These criteria are formulated in isotropic function spaces and do not account for the D-M interaction or the $V$-flow term. The present work extends these results by incorporating both effects and establishing pressure-dependent blow-up criteria in anisotropic Lebesgue spaces.
\smallbreak

For additional results on global existence, uniqueness, and regularity in various functional settings, we refer to \cite{DZ20,QW24,WG17,WYZ25,WLY18,ZLY16}.
\smallbreak

Motivated by the anisotropic pressure criteria established by Liu and Wang  \cite{LW18}  for nematic liquid-crystal flows, we extend the criteria \eqref{LW18 criterion 1}--\eqref{LW18 criterion 3} to the NSLL system \eqref{NSLL}--\eqref{far field behaviors}. A distinctive feature of our approach is the use of homogeneous Besov space estimates for the magnetization gradient. By coupling the $L^4$-energy estimates with the lower-order Sobolev energy estimates, we obtain blow-up criteria involving $\|\nabla d\|_{\dot{B}^0_{\infty,\infty}}^2$ in place of the term $\|\nabla d\|_{L^4}^8$ used in \cite{LW18}, with an additional $L^4$-integrability condition in the criterion involving a single directional derivative of the pressure.
The D-M interaction and the prescribed $V$-flow introduce additional nonlinear terms that are not invariant under the standard parabolic scaling of the corresponding nematic liquid-crystal system. These terms require separate treatment in the energy estimates, particularly in the estimates of $I_5$, $I_6$, $I_7$,  $J_5$, $J_6$ and $J_7$ in Section 3.
\smallbreak

Before presenting our main results, we recall the following local existence result from \cite{HWYQ24}. Throughout this paper, we consider the normalized case $\nu=\alpha_0=\beta_0=\lambda=1$ and $f=0$.
\smallbreak

\begin{proposition}\label{local existence}
Let $s\ge 2$, and suppose that $V\in H^{s+2}(\mathbb{R}^3)$ is time-independent, $u_0 \in H^s(\mathbb{R}^3, \mathbb{R}^3)$ with $\nabla \cdot u_0 = 0$, and $d_0 \in H^{s+1}_{\bar{d}}(\mathbb{R}^3, \mathbb{S}^2)$. Then there exists a time $T>0$ such that the system \eqref{NSLL}--\eqref{far field behaviors} admits a unique local strong solution $(u, d)$ satisfying
\begin{equation}
\begin{cases}\label{de1.1}
u \in C([0, T], H^s(\mathbb{R}^3, \mathbb{R}^3)) \cap C^1([0, T], H^{s-2}(\mathbb{R}^3, \mathbb{R}^3)), \\
d \in C([0, T], H_{\bar{d}}^{s+1}(\mathbb{R}^3, \mathbb{S}^2)) \cap C^1([0, T], H_{\bar{d}}^{s-1}(\mathbb{R}^3, \mathbb{S}^2)),
\end{cases}
\end{equation}
where $H^s_{\bar{d}}(\mathbb{R}^3, \mathbb{S}^2) := \left\{ d : d - \bar{d} \in H^s(\mathbb{R}^3, \mathbb{R}^3), |d| = 1\ \text{ a.e. in }\ \mathbb{R}^3 \right\}.$
\end{proposition}

For the remainder of the paper we take $s=3$. By the Sobolev embedding theorem, the assumption $V\in H^5(\mathbb{R}^3)$ implies that $V\in W^{3,\infty}(\mathbb{R}^3)$.  In particular,
\begin{equation*}
\|V\|_{L^\infty}, \ \ \|\nabla V\|_{L^\infty}, \ \ \|\Delta V\|_{L^\infty},\ \ \|\nabla\Delta V\|_{L^\infty}<\infty.
\end{equation*}
These bounds will be used to control the terms involving the prescribed field $V$.  We now state the main results.

\begin{theorem}\label{th:P}
Let $u_0 \in H^3(\mathbb{R}^3, \mathbb{R}^3)$ with $\nabla \cdot u_0 = 0$, let $d_0 \in H^4_{\bar{d}}(\mathbb{R}^3, \mathbb{S}^2)$, and let $V\in H^5(\mathbb{R}^3)$ be time-independent. Let $T_{*} > 0$ denote the maximal existence time of the unique local strong solution $(u, d)$ to system \eqref{NSLL}--\eqref{far field behaviors}, which satisfies \eqref{de1.1} on every interval $[0,T]$ with $0 < T < T_{*}$.  If $T_{*} < +\infty$, then
\begin{equation}\label{th:P eq}
\int_{0}^{T_{*}} \left(
\Bigl\|\bigl\|\|P(\cdot,t)\|_{L^{p}_{x_1}}\bigr\|_{L^{q}_{x_2}}\Bigr\|_{L^{r}_{x_3}}^{\kappa}
+ \|\nabla d(\cdot,t)\|_{\dot {B}^0_{\infty,\infty}}^2
\right)\,dt=\infty,
\end{equation}
where
\begin{equation*}
\frac{2}{\kappa}+\frac{1}{p}+\frac{1}{q}+\frac{1}{r}=2, \quad 2\leq p,q,r\leq\infty, \quad 1-\Big(\frac{1}{p}+\frac{1}{q}+\frac{1}{r}\Big)\ge0.
\end{equation*}
\end{theorem}

\begin{theorem}\label{th:grad P}
Under the assumptions of Theorem \ref{th:P}, if $T_{*}<+\infty$, then
\begin{equation}\label{th:grad P eq}
\int_{0}^{T_{*}} \left(
\left\| \left\| \left\| \nabla P(\cdot,t) \right\|_{L^{p}_{x_1}} \right\|_{L^{q}_{x_2}} \right\|_{L^{r}_{x_3}}^\kappa
+ \|\nabla d(\cdot,t)\|_{\dot {B}^0_{\infty,\infty}}^2
\right)\,dt=\infty,
\end{equation}
with
\begin{equation*}
\frac{2}{\kappa}+\frac{1}{p}+\frac{1}{q}+\frac{1}{r}=3, \quad 1\leq p,q,r\leq\infty, \quad 1-\Big(\frac{1}{2p}+\frac{1}{2q}+\frac{1}{2r}\Big)\ge0.
\end{equation*}
\end{theorem}

\begin{theorem}\label{th:d3 P}
Under the assumptions of Theorem \ref{th:P}, if $T_{*}<+\infty$, then
\begin{equation}\label{th:d3 P eq}
\int_{0}^{T_{*}} \left(
\Bigl\|\bigl\|\partial_3P(\cdot,t)\bigr\|_{L^{\gamma}_{x_3}}\Bigr\|_{L^{\alpha}_{x_1x_2}}^{\kappa}
+ \|\nabla d(\cdot,t)\|_{\dot {B}^0_{\infty,\infty}}^2
+ \|\nabla d(\cdot,t)\|_{L^4}^4
\right)\,dt=\infty,
\end{equation}
with
\begin{equation*}
\frac{2}{\kappa}+\frac{1}{\gamma}+\frac{2}{\alpha}=k\in[2,3), \quad \frac{3}{k}\leq\gamma\leq\alpha<\frac{1}{k-2}.
\end{equation*}
\end{theorem}

For notational convenience, we denote the exponents $\kappa$ appearing in Theorems \ref{th:P}, \ref{th:grad P} and \ref{th:d3 P} by  $\kappa_1$, $\kappa_2$ and $\kappa_3$, respectively. They are determined by
\begin{equation}\label{def:kappa eq}
\frac{2}{\kappa_1}+\frac{1}{p}+\frac{1}{q}+\frac{1}{r}=2,\qquad
\frac{2}{\kappa_2}+\frac{1}{p}+\frac{1}{q}+\frac{1}{r}=3,\qquad
\frac{2}{\kappa_3}+\frac{1}{\gamma}+\frac{2}{\alpha}=k,
\end{equation}
equivalently,
\begin{equation*}
\kappa_1=\frac{2}{2-\bigl(\frac{1}{p}+\frac{1}{q}+\frac{1}{r}\bigr)},\qquad
\kappa_2=\frac{2}{3-\bigl(\frac{1}{p}+\frac{1}{q}+\frac{1}{r}\bigr)},\qquad
\kappa_3=\frac{2\alpha\gamma}{k\alpha\gamma-\alpha-2\gamma}.
\end{equation*}

\begin{remark}\label{rem:endpoint d3 P}
When $\gamma=\alpha=\frac{3}{k}$, the relation $\frac{2}{\kappa_3}+\frac{1}{\gamma}+\frac{2}{\alpha}=k$ forces $\kappa_3=\infty$, so that the corresponding time-integrability exponent of the pressure term in \eqref{th:d3 P eq} is infinite. In this endpoint case, the time-integrability condition on the pressure term is interpreted in the $L^\infty(0,T_*)$ sense. More precisely, the blow-up criterion takes the following form:
\begin{equation*}
\operatorname*{ess\,sup}_{0<t<T_{*}}
\Bigl\|\bigl\|\partial_3P(\cdot,t)\bigr\|_{L^{\frac{3}{k}}_{x_3}}\Bigr\|_{L^{\frac{3}{k}}_{x_1x_2}}
=\infty
\quad\text{or}\quad
\int_0^{T_{*}}\Bigl(\|\nabla d(\cdot,t)\|_{\dot {B}^0_{\infty,\infty}}^2+\|\nabla d(\cdot,t)\|_{L^4}^4\Bigr)\,dt=\infty.
\end{equation*}
\end{remark}

\begin{remark}\label{rem:d3 extra}
In contrast to the proofs of Theorems \ref{th:P} and \ref{th:grad P}, the coefficient $\mathcal {Y}(t)$  arising in the proof of Theorem \ref{th:d3 P} contains the additional terms  $\|u\|_{L^{\bar p}}^{\bar q}+\|\nabla d\|_{L^{\bar p}}^{\bar q}$, which necessitate the inclusion of the extra term in \eqref{th:d3 P eq}.  By Lemma \ref{lemma GN} and \eqref{basic energy}, $\|u\|_{L^{\bar p}}^{\bar q}\le C\|\nabla u\|_{L^2}^2$
is time-integrable, while the same interpolation inequality yields only $\|\nabla d\|_{L^{\bar p}}^{\bar q}\le C\|\Delta d\|_{L^2}^2$. Since $\|\Delta d\|_{L^2}^2$ is not directly controlled by the basic energy estimates, we use the decomposition \eqref{identity d cross Delta d} to split $\|\Delta d\|_{L^2}^2=\|d\times\Delta d\|_{L^2}^2+\|\nabla d\|_{L^4}^4$, where $\|d\times\Delta d\|_{L^2}^2$ is controlled by the basic energy estimate \eqref{basic energy}. This explains the presence of the additional term $\|\nabla d\|_{L^4}^4$ in the criterion.
\end{remark}

\begin{remark}\label{rem:isotropic}
When $p=q=r$, the anisotropic Lebesgue norm reduces to the usual isotropic norm $\|\cdot\|_{L^p}$. In this case, the relation between the pressure-integrability exponents in Theorem \ref{th:P} reduces to $\frac{2}{\kappa_1}+\frac{3}{p}=2$, which coincides with the critical exponent relation in the isotropic pressure criterion established by Liu \cite{L15}.
The gradient term for the magnetization field is measured in $\|\nabla d\|_{\dot B^0_{\infty,\infty}}^2$ rather than the $\|\nabla d\|_{L^4}^8$ used in \cite{L15}, reflecting the $L^4$--$H^2$ coupling in our proof. The anisotropic formulation has the advantage of allowing different integrability exponents in different spatial directions, thereby providing a finer description of the directional integrability of the pressure.
\end{remark}

\begin{theorem}\label{logarithmic version}
The blow-up criteria established in Theorems  \ref{th:P}--\ref{th:d3 P} admit logarithmic refinements. In particular, under the assumptions of Theorem \ref{th:P}, if $T_*<\infty$, then
\begin{equation}\label{th:P log eq}
\int_{0}^{T_{*}}\frac{\mathcal X(t)^{\kappa_1}+ \|\nabla d(\cdot,t)\|_{\dot {B}^0_{\infty,\infty}}^2}{1+\ln\bigl(e+\|\nabla d(\cdot,t)\|_{L^4}\bigr)}\,dt=\infty,
\end{equation}
where
\begin{equation}\label{def:X eq}
\mathcal X(t):=
\begin{cases}
\Bigl\|\bigl\|\|P(\cdot,t)\|_{L^{p}_{x_1}}\bigr\|_{L^{q}_{x_2}}\Bigr\|_{L^{r}_{x_3}}
&\text{for Theorem \ref{th:P}},\\
\Bigl\|\bigl\|\|\nabla P(\cdot,t)\|_{L^{p}_{x_1}}\bigr\|_{L^{q}_{x_2}}\Bigr\|_{L^{r}_{x_3}}
&\text{for Theorem \ref{th:grad P}},\\
\Bigl\|\bigl\|\partial_3P(\cdot,t)\bigr\|_{L^{\gamma}_{x_3}}\Bigr\|_{L^{\alpha}_{x_1x_2}}
&\text{for Theorem \ref{th:d3 P}}.
\end{cases}
\end{equation}
\end{theorem}

\begin{theorem}\label{th:endpoint log}
Under the assumptions of Theorem \ref{th:d3 P}, let $k\in[2,3)$. If
$T_{*}<+\infty$, then at the endpoint $\gamma=\alpha=\frac{3}{k}$,
\begin{equation}\label{th:endpoint log eq}
\operatorname*{ess\,sup}_{0<t<T_{*}}\Bigl\|\bigl\|\partial_3P(\cdot,t)\bigr\|_{L^{\frac{3}{k}}_{x_3}}\Bigr\|_{L^{\frac{3}{k}}_{x_1x_2}}=\infty
\quad\text{or}\quad
\int_0^{T_{*}}\frac{\|\nabla d(\cdot,t)\|_{\dot {B}^0_{\infty,\infty}}^2+\|\nabla d(\cdot,t)\|_{L^4}^4}{1+\ln\bigl(e+\|\nabla d(\cdot,t)\|_{L^4}\bigr)}\,dt=\infty.
\end{equation}
\end{theorem}
\begin{remark}\label{rem:endpoint log comparison}
The logarithmic refinement in Theorem \ref{th:endpoint log} applies only to the magnetization term: At the endpoint $\gamma=\alpha=\frac{3}{k}$, the time-integrability exponent $\kappa_3$ is infinite. Accordingly, the logarithmic refinement is applied only to the magnetization terms, while the $L^\infty$-in-time condition on the pressure derivative remains unchanged.
Since $\ln\bigl(e+\|\nabla d\|_{L^4}\bigr)\ge1$, the integrand in Theorem \ref{th:endpoint log} is pointwise no larger than $\|\nabla d\|_{\dot B^0_{\infty,\infty}}^2+\|\nabla d\|_{L^4}^4$; hence the criterion in Theorem \ref{th:endpoint log} is stronger than that in Remark \ref{rem:endpoint d3 P}, and is therefore a genuine logarithmic improvement.
\end{remark}

The remainder of this paper is organized as follows. In Section 2, we derive an equivalent formulation of system \eqref{NSLL}, introduce the relevant anisotropic Lebesgue spaces, and recall several auxiliary inequalities used in the subsequent analysis. Section 3 is devoted to the proofs of Theorems \ref{th:P}--\ref{th:d3 P}. These proofs are presented within a unified framework, with the main differences arising in the estimates of the pressure contribution $I_1$ in Lemma \ref{lemma:I1} and the time integrability of the resulting coefficient $\mathcal {Y}(t)$ in  \eqref{Et}. In Section 4, we establish the logarithmic refinements stated in Theorems \ref{logarithmic version} and \ref{th:endpoint log}. Throughout this paper, $C$ and $c$ denote generic positive constants that may vary from line to line. The notation $C(\varepsilon)$ denotes a positive constant depending on $\varepsilon$, while $c(\varepsilon)$ represents a sufficiently small coefficient when $\varepsilon>0$ is chosen appropriately.

\section{Preliminaries}
We first derive an equivalent formulation of system \eqref{NSLL} under the unit-length constraint $|d|=1$. Using the vector triple product identity, we obtain
\begin{equation*}
d\times(d\times \Delta d)=(d\cdot\Delta d)d-(d\cdot d)\Delta d.
\end{equation*}
Differentiating the unit-length constraint $|d|^2=1$, we obtain $d\cdot \nabla d=0$ and $d\cdot\Delta d=-|\nabla d|^2$. Consequently,
\begin{equation*}
d\times(d\times \Delta d)=-\Delta d-d|\nabla d|^2.
\end{equation*}
Under the normalization introduced in Section 1, system \eqref{NSLL} can be rewritten as follows:
\begin{equation}\label{rewritten equations of d}
\begin{cases}
\partial_t u\ + u \cdot \nabla u + \nabla P = \Delta u -  \nabla \cdot (\nabla d \odot\nabla d),\\
\nabla \cdot u = 0,\\
\partial_{t}d\!+\!u\cdot\nabla d\!+\!d\times(\Delta d\!+\!V\cdot\nabla d\!+\!\nabla\times d)\!+\!d\times (d\times(V\cdot\nabla d\!+\!\nabla\times d))=\Delta d\!+\!|\nabla d|^2d.
\end{cases}
\end{equation}
\smallbreak

We next recall the anisotropic Lebesgue spaces and the pressure estimates.
\begin{definition}[Anisotropic Lebesgue spaces]
Let $1\leq p,q,r\leq\infty$. The anisotropic Lebesgue space $L^{p}_{x_1}L^{q}_{x_2}L^{r}_{x_3}(\mathbb {R}^3)$  consists of all measurable functions $f$ on $\mathbb {R}^3$ for which the following mixed norm is finite:
\begin{equation}\label{aniso norm}
\|f\|_{L^{p}_{x_1}L^{q}_{x_2}L^{r}_{x_3}}
:=
\Big\|\big\|\,\|f\|_{L^{p}_{x_1}}\,\big\|_{L^{q}_{x_2}}\,\Big\|_{L^{r}_{x_3}},
\end{equation}
where the Lebesgue norms are taken successively in the variables $x_1,x_2,x_3$. More explicitly,
\begin{equation*}
\|f\|_{L^{p}_{x_1}L^{q}_{x_2}L^{r}_{x_3}}
=\left\{\int_{\mathbb {R}}\left(\int_{\mathbb {R}}\left(\int_{\mathbb {R}}|f(x_1,x_2,x_3)|^p dx_1\right)^{\frac{q}{p}} dx_2\right)^{\frac{r}{q}} dx_3\right\}^{\frac{1}{r}},
\end{equation*}
with the usual modifications if any of the exponents is equal to $\infty$. When $p=q=r=s$, the mixed-norm space reduces to the standard Lebesgue space $L^p(\mathbb {R}^3)$.
Similarly, for $1\leq a,b\leq\infty$, we define the mixed-norm spaces $L^{a}_{x_1}L^{b}_{x_2x_3}(\mathbb {R}^3)$ and $L^{a}_{x_3}L^{b}_{x_1x_2}(\mathbb {R}^3)$ by the iterated norms
\begin{equation*}
\|f\|_{L^{a}_{x_1}L^{b}_{x_2x_3}}
:=\Bigl\|\bigl\|f\|_{L^{a}_{x_1}}\Bigr\|_{L^{b}_{x_2x_3}},
\qquad
\|f\|_{L^{a}_{x_3}L^{b}_{x_1x_2}}
:=\Bigl\|\bigl\|f\|_{L^{a}_{x_3}}\Bigr\|_{L^{b}_{x_1x_2}},
\end{equation*}
where the $L^a$-norm is taken first with respect to the distinguished spatial variable and then the $L^b$-norm in the remaining two variables. In particular, the spaces $L^{\gamma}_{x_3}L^{\alpha}_{x_1x_2}(\mathbb {R}^3)$ in Theorem \ref{th:d3 P} and $L^{\gamma}_{x_1}L^{\alpha}_{x_2x_3}(\mathbb {R}^3)$ in Lemma \ref{lemma LW trilinear} below are defined according to this convention.
\end{definition}

\begin{lemma}[Pressure estimates]\label{lemma pressure estimates}
Let $1<s<\infty$. Then the pressure $P$ satisfies
\begin{equation}\label{pressure Ls}
\|P\|_{L^s} \leq C(\|u\|_{L^{2s}}^2 + \|\nabla d\|_{L^{2s}}^2),
\end{equation}
and
\begin{equation}\label{grad pressure Ls}
\|\nabla P\|_{L^s} \leq C(\||u||\nabla u|\|_{L^s} + \||\nabla d||\nabla^2 d|\|_{L^s}).
\end{equation}
\end{lemma}

We also need the standard Gagliardo--Nirenberg inequality (cf. \cite{FFRS21, N59}),  the product and commutator estimates (cf. \cite{KP88}).
\begin{lemma}[Gagliardo--Nirenberg inequality]\label{lemma GN}
Let $0\leq k\leq j<m$ be integers, and let $1\leq p,q,r\leq\infty$. Suppose that
$u\in W^{m,r}(\mathbb {R}^3)
\cap W^{k,q}(\mathbb {R}^3)$,
and that
$\frac{j-k}{m-k}\leq\theta\leq1$,
where
$$
\frac1p-\frac j3
=
\theta\left(\frac1r-\frac m3\right)
+
(1-\theta)\left(\frac1q-\frac k3\right).
$$
If $1<r<\infty$ and $m-j-3/r\in\mathbb N_0$, we additionally require $\theta<1$. Then there exists a constant $C>0$, depending only on $m,j,k,p,q,r,\theta$, such that
\begin{equation}\label{Gagliardo--Nirenberg inequality}
\|\nabla^j u\|_{L^p}
\leq C
\|\nabla^m u\|_{L^r}^{\theta}
\|\nabla^k u\|_{L^q}^{1-\theta}.
\end{equation}
\end{lemma}

\begin{lemma}[Product and commutator estimates]\label{lemma Product and commutator estimates}
Let $s>0$, and let the exponents $p,p_i,q_i\in(1,\infty)$, $i=1,2$, satisfy
\begin{equation*}
\frac{1}{p} = \frac{1}{p_1} + \frac{1}{q_1} = \frac{1}{p_2} + \frac{1}{q_2}.
\end{equation*}
Then the following estimates hold:
\begin{align*}
\|\Lambda^s(fg)\|_{L^p}
&\leq C\big(\|f\|_{L^{p_1}}\|\Lambda^s g\|_{L^{q_1}} + \|\Lambda^s f\|_{L^{p_2}}\|g\|_{L^{q_2}}\big), \\
\|\Lambda^s(fg) - f\Lambda^s g\|_{L^p}
&\leq C\big(\|\Lambda f\|_{L^{p_1}}\|\Lambda^{s-1}g\|_{L^{q_1}} + \|\Lambda^s f\|_{L^{p_2}}\|g\|_{L^{q_2}}\big),
\end{align*}
where $\Lambda:=\sqrt{-\Delta}$.
\end{lemma}

The following Besov interpolation inequality is very important in the proofs of our main results, we refer to \cite{BCD11} for the proof.

\begin{lemma}[Besov interpolation]\label{lemma besov interp}
Let $\alpha>0$ and $1<q<p<\infty$. Then there exists $C>0$ such that
\begin{equation}\label{besov interp eq}
\|f\|_{L^p}\leq C\|f\|_{\dot {B}^{-\alpha}_{\infty,\infty}}^{1-\frac{q}{p}}
\|f\|_{\dot {B}^{\alpha(\frac{p}{q}-1)}_{q,q}}^{\frac{q}{p}}.
\end{equation}
\end{lemma}

In particular, taking $p=4$, $q=2$ and $\alpha=1$ in \eqref{besov interp eq} and using the equivalence of the norms $\|\Delta d\|_{\dot {B}^{-1}_{\infty,\infty}}$ and $\|\nabla d\|_{\dot {B}^0_{\infty,\infty}}$, we obtain
\begin{equation}\label{key interp}
\|\Delta d\|_{L^4}^2\leq C\|\nabla d\|_{\dot {B}^0_{\infty,\infty}}\|\nabla\Delta d\|_{L^2}.
\end{equation}
Moreover, by  the pointwise identity $|\nabla d|^2=-d\cdot\Delta d\leq |\Delta d|$ ($|d|=1$), we obtain the estimate $\|\nabla d\|_{L^8}^2\leq \|\Delta d\|_{L^4}$, which yields
\begin{equation}\label{key interp 2}
\|\nabla d\|_{L^8}^4\leq C\|\nabla d\|_{\dot {B}^0_{\infty,\infty}}\|\nabla\Delta d\|_{L^2}.
\end{equation}

The following anisotropic interpolation inequalities play a crucial role in the pressure estimates. Their proofs rely on iterated one-dimensional Sobolev embeddings, Minkowski's integral inequality, and Plancherel's theorem. We refer to Liu--Wang \cite{LW18} for further details.

\begin{lemma}[Anisotropic Gagliardo--Nirenberg inequality I]\label{lemma aniso GN I}
Let $2\leq p,q,r\leq\infty$ and $1-(\frac{1}{p}+\frac{1}{q}+\frac{1}{r})\ge0$. Then there exists a constant $C>0$ such that for every $f\in C_0^\infty(\mathbb {R}^3)$,
\begin{equation}\label{aniso GN I eq}
\Big\|\big\|\|f\|_{L^{\frac{2p}{p-2}}_{x_1}}\big\|_{L^{\frac{2q}{q-2}}_{x_2}}\Big\|_{L^{\frac{2r}{r-2}}_{x_3}}
\leq C\|\partial_1 f\|_{L^2}^{\frac{1}{p}}
\|\partial_2 f\|_{L^2}^{\frac{1}{q}}
\|\partial_3 f\|_{L^2}^{\frac{1}{r}}
\|f\|_{L^2}^{1-(\frac{1}{p}+\frac{1}{q}+\frac{1}{r})},
\end{equation}
with the convention that $\frac{2p}{p-2}=\infty$ when $p=2$, and similarly for $q$ and $r$.
\end{lemma}

\begin{lemma}[Anisotropic Gagliardo--Nirenberg inequality II]\label{lemma aniso GN II}
Let $1\leq p,q,r\leq\infty$ and $1-(\frac{1}{2p}+\frac{1}{2q}+\frac{1}{2r})\ge0$. Then there exists $C>0$ such that, for every $f\in C_0^\infty(\mathbb {R}^3)$,
\begin{equation}\label{aniso GN II eq}
\Big\|\big\|\|f\|_{L^{\frac{2p}{p-1}}_{x_1}}\big\|_{L^{\frac{2q}{q-1}}_{x_2}}\Big\|_{L^{\frac{2r}{r-1}}_{x_3}}
\leq C\|\partial_1 f\|_{L^2}^{\frac{1}{2p}}
\|\partial_2 f\|_{L^2}^{\frac{1}{2q}}
\|\partial_3 f\|_{L^2}^{\frac{1}{2r}}
\|f\|_{L^2}^{1-(\frac{1}{2p}+\frac{1}{2q}+\frac{1}{2r})},
\end{equation}
with the convention  that $\frac{2p}{p-1}=\infty$ when $p=1$,  and similarly for $q$ and $r$.
\end{lemma}

Finally, let us recall the following trilinear estimate from \cite{LW18}.

\begin{lemma}[Trilinear estimate]\label{lemma LW trilinear}
Let $1 \leq \gamma, \alpha, \xi, a, t \leq \infty$, $1 < s \leq \infty$, and $0 \leq \theta \leq 1$. Then there exists a constant $C>0$ such that
\begin{equation}\label{LW trilinear}
\begin{aligned}
\left|\int_{\mathbb{R}^3} fgh \,dx\right|
&\leq C \left\| \|\partial_1 f\|_{L^\gamma_{x_1}} \right\|_{L^\alpha_{x_2x_3}}^{\frac{1}{s}}
\left\| \|\partial_1 f\|_{L^\gamma_{x_1}} \right\|_{L^{\theta(s-1)t}_{x_2x_3}}^{\frac{\theta(s-1)}{s}}
\left\| \|f\|_{L^\xi_{x_1}} \right\|_{L^{(1-\theta)(s-1)a}_{x_2x_3}}^{\frac{(1-\theta)(s-1)}{s}} \\
&\quad \times \|g\|_{L^2}^{\frac{s-1}{s}} \|(\partial_2, \partial_3)g\|_{L^2}^{\frac{1}{s}}
\|h\|_{L^2}^{\frac{s-1}{s}} \|(\partial_2, \partial_3)h\|_{L^2}^{\frac{1}{s}},
\end{aligned}
\end{equation}
for $f, g, h \in C_0^\infty(\mathbb{R}^3)$, where the parameters $\gamma, \alpha, \xi, s, \theta, a, t$ satisfy
\begin{equation}\label{LW param 1}
\frac{1}{a} + \frac{1}{t} = \frac{\alpha - 1}{\alpha},
\end{equation}
and
\begin{equation}\label{LW param 2}
\frac{1}{(s-1)\gamma} + \frac{\theta}{\gamma} = \frac{1 - \theta}{\xi(\gamma - 1)}.
\end{equation}
\end{lemma}

\section{Proofs of Theorem \ref{th:P}--\ref{th:d3 P}}
We establish Theorems \ref{th:P}--\ref{th:d3 P}  within a unified framework. We begin by recalling the basic energy estimate for system  \eqref{rewritten equations of d}; see \cite{LZ261}.  Testing the first equation with $u$ and the third equation with $-\Delta d$, and using $|d|=1$, $\nabla\cdot u=0$, $d\cdot\nabla d=0$, $d\cdot\Delta d=-|\nabla d|^2$ and the boundedness of $\|(V,\nabla V)\|_{L^\infty}$, one obtains
\begin{align}\label{basic energy}
\sup_{0\leq t<T_{*}}\bigl(\|u(t)\|_{L^2}^2+\|\nabla d(t)\|_{L^2}^2\bigr)&+\int_0^{T_{*}}\bigl(\|\nabla u\|_{L^2}^2+\|d\times\Delta d\|_{L^2}^2\bigr)\nonumber\\
&\leq \left(\|u_0\|_{L^2}^2 +\|\nabla d_0\|_{L^2}^2 \right)\exp\left\{C \int_0^{T_{*}} \left(\|V\|_{L^\infty} +1\right)\,dt\right\}.
\end{align}
Using the orthogonal decomposition $\Delta d=(d\cdot\Delta d)d-d\times(d\times\Delta d)$, we obtain the following square modulus identity:
\begin{equation}\label{identity d cross Delta d}
|d\times\Delta d|^2=|\Delta d|^2-|\nabla d|^4.
\end{equation}
\smallbreak

We argue by contradiction. Suppose that $T_*<\infty$ and that the blow-up criteria stated in Theorems \ref{th:P}--\ref{th:d3 P} fail in their respective cases. Then there exists a constant $M_0>0$ such that the corresponding space-time quantities are bounded by $M_0$.  Recall the exponents $\kappa_1,\kappa_2,\kappa_3$ defined in \eqref{def:kappa eq}.
When $\gamma=\alpha=\frac{3}{k}$ in Theorem \ref{th:d3 P}, we set $\kappa_3=\infty$, meaning that the mixed norm
\begin{equation*}
\Bigl\|\bigl\|\partial_3P(\cdot,t)\bigr\|_{L^{\gamma}_{x_3}}\Bigr\|_{L^{\alpha}_{x_1x_2}}
\end{equation*}
is essentially bounded in time on $(0,T_{*})$.
\smallbreak

With the above notation, the three contradiction assumptions can be stated as follows. To prove Theorem \ref{th:P},  if \eqref{th:P eq} fails, then there exists $M_0>0$ such that
\begin{equation}\label{contradiction P}
\int_0^{T_{*}}\Big(
\Bigl\|\bigl\|\|P(\cdot,t)\|_{L^{p}_{x_1}}\bigr\|_{L^{q}_{x_2}}\Bigr\|_{L^{r}_{x_3}}^{\kappa_1}
+\|\nabla d(\cdot,t)\|_{\dot {B}^0_{\infty,\infty}}^2
\Big)dt\leq M_0.
\end{equation}
To prove Theorem \ref{th:grad P}, if \eqref{th:grad P eq} fails, then there exists $M_0>0$ such that
\begin{equation}\label{contradiction grad P}
\int_0^{T_{*}}\Big(
\Bigl\|\bigl\|\|\nabla P(\cdot,t)\|_{L^{p}_{x_1}}\bigr\|_{L^{q}_{x_2}}\Bigr\|_{L^{r}_{x_3}}^{\kappa_2}
+\|\nabla d(\cdot,t)\|_{\dot {B}^0_{\infty,\infty}}^2
\Big)dt\leq M_0.
\end{equation}
To prove Theorem \ref{th:d3 P}, if \eqref{th:d3 P eq} fails, then there exists $M_0>0$ such that
\begin{equation}\label{contradiction d3 P}
\int_0^{T_{*}}\Big(
\Bigl\|\bigl\|\partial_3P(\cdot,t)\bigr\|_{L^{\gamma}_{x_3}}\Bigr\|_{L^{\alpha}_{x_1x_2}}^{\kappa_3}
+\|\nabla d(\cdot,t)\|_{\dot {B}^0_{\infty,\infty}}^2
+\|\nabla d(\cdot,t)\|_{L^4}^4
\Big)dt\leq M_0.
\end{equation}
In the endpoint case $\gamma=\alpha=\frac{3}{k}$, the assumption \eqref{contradiction d3 P} is understood as
\begin{equation*}
\operatorname*{ess\,sup}_{0<t<T_{*}}\Bigl\|\bigl\|\partial_3P(\cdot,t)\bigr\|_{L^{\gamma}_{x_3}}\Bigr\|_{L^{\alpha}_{x_1x_2}}\leq M_0
\quad\text{and}\quad
\int_0^{T_{*}}\Bigl(\|\nabla d(\cdot,t)\|_{\dot {B}^0_{\infty,\infty}}^2+\|\nabla d(\cdot,t)\|_{L^4}^4\Bigr)\,dt\leq M_0.
\end{equation*}

\subsection*{Step 1: $L^4$-energy estimates and control of the pressure term}
Testing the first equation of \eqref{rewritten equations of d} with $4|u|^2u$, integrating with respect to $x$ over $\mathbb{R}^3$, and using integration by parts, we obtain
\begin{align}\label{L4 energy of u}
\frac{d}{dt}\|u\|_{L^4}^4
+4\||u||\nabla u|\|_{L^2}^2
+2\|\nabla |u|^2\|_{L^2}^2
= -4\int_{\mathbb{R}^3}\nabla P\cdot |u|^2 u\,dx
-4\int_{\mathbb{R}^3}\nabla\cdot(\nabla d\odot\nabla d)\cdot |u|^2u\,dx,
\end{align}
where we have used the divergence-free condition $\nabla \cdot u=0$ to deduce
\begin{align*}
\int_{\mathbb{R}^3}(u\cdot\nabla)u\cdot |u|^2u\,dx
=\frac{1}{4}\int_{\mathbb{R}^3}u\cdot\nabla |u|^4\,dx
=-\frac{1}{4}\int_{\mathbb{R}^3}(\nabla \cdot u)|u|^4\,dx=0.
\end{align*}
Taking the spatial gradient of the third equation of \eqref{rewritten equations of d} and testing the resulting equation with $4|\nabla d|^2\nabla d$, integrating with respect to $x$ over $\mathbb{R}^3$, and using integration by parts, we obtain
\begin{align}\label{L4 energy of nabla d}
\frac{d}{dt}\|\nabla d\|_{L^4}^4
&+4\|\,|\nabla d|\,|\nabla^2 d|\,\|_{L^2}^2
+2\|\nabla |\nabla d|^2\|_{L^2}^2\nonumber\\
&= -4\int_{\mathbb{R}^3}\nabla((u\cdot\nabla)d)\cdot |\nabla d|^2\nabla d\,dx
+4\int_{\mathbb{R}^3}\nabla(|\nabla d|^2d)\cdot |\nabla d|^2\nabla d\,dx\nonumber\\
&\quad -4\int_{\mathbb{R}^3}\nabla(d\times\Delta d)\cdot |\nabla d|^2\nabla d\,dx
-4\int_{\mathbb{R}^3}\nabla(d\times(V\cdot\nabla d+\nabla\times d))\cdot |\nabla d|^2\nabla d\,dx\nonumber\\
&\quad -4\int_{\mathbb{R}^3}\nabla(d\times(d\times(V\cdot\nabla d+\nabla\times d)))\cdot |\nabla d|^2\nabla d\,dx,
\end{align}
where we have used the fact that $|d|=1$ implies $d\cdot\Delta d=-|\nabla d|^2$. Combining \eqref{L4 energy of u} and \eqref{L4 energy of nabla d}, we obtain
\begin{align}\label{L4 energy combined}
&\frac{d}{dt}\Big(\|u\|_{L^4}^4+\|\nabla d\|_{L^4}^4\Big)
+4\||u||\nabla u|\|_{L^2}^2
+2\|\nabla|u|^2\|_{L^2}^2
+4\||\nabla d||\nabla^2 d|\|_{L^2}^2
+2\|\nabla|\nabla d|^2\|_{L^2}^2\nonumber\\
&= -4\int_{\mathbb{R}^3}\nabla P\cdot |u|^2u\,dx
-4\int_{\mathbb{R}^3}\nabla\cdot(\nabla d\odot\nabla d)\cdot |u|^2u\,dx\nonumber\\
&\quad -4\int_{\mathbb{R}^3}\nabla((u\cdot\nabla)d)\cdot |\nabla d|^2\nabla d\,dx
+4\int_{\mathbb{R}^3}\nabla(|\nabla d|^2d)\cdot |\nabla d|^2\nabla d\,dx\nonumber\\
&\quad -4\int_{\mathbb{R}^3}\nabla(d\times\Delta d)\cdot |\nabla d|^2\nabla d\,dx
-4\int_{\mathbb{R}^3}\nabla(d\times(V\cdot\nabla d+\nabla\times d))\cdot |\nabla d|^2\nabla d\,dx\nonumber\\
&\quad -4\int_{\mathbb{R}^3}\nabla(d\times(d\times(V\cdot\nabla d+\nabla\times d)))\cdot |\nabla d|^2\nabla d\,dx\nonumber\\
&:=I_1+I_2+I_3+I_4+I_5+I_6+I_7.
\end{align}
We label the seven terms on the right-hand side of \eqref{L4 energy combined} as $I_i$ $(i=1,2,\dots,7)$.
\smallbreak

The main difficulty in deriving the $L^4$-energy estimate from \eqref{L4 energy combined} lies in controlling the pressure contribution $I_1$, which has no definite sign. Using the divergence-free condition and integration by parts, we transfer the derivative from the pressure to the test function. This allows us to estimate $I_1$ in terms of the integral $\int_{\mathbb {R}^3}|P|^2|u|^2\,dx$. Depending on whether the available information concerns $P$,  $\nabla P$, or $\partial_3P$, we employ different anisotropic interpolation inequalities to control the pressure contribution.

\begin{lemma}\label{lemma:I1}
Let $I_1$ be the pressure contribution in \eqref{L4 energy combined}, and let $\kappa_1$, $\kappa_2$, $\kappa_3$ be given by \eqref{def:kappa eq}. The following estimates hold.
\begin{enumerate}
\item[(a)] Under the assumptions of Theorem \ref{th:P},
\begin{equation}\label{estimate of I_1}
\begin{aligned}
I_1&\leq \varepsilon\bigl(\|\nabla|u|^2\|_{L^2}^2+\||u||\nabla u|\|_{L^2}^2+\||\nabla d||\nabla^2 d|\|_{L^2}^2\bigr)\\
&\quad+C (\varepsilon)\,	\Bigl\|\bigl\|\|P(\cdot,t)\|_{L^{p}_{x_1}}\bigr\|_{L^{q}_{x_2}}\Bigr\|_{L^{r}_{x_3}}^{\kappa_1}\bigl(\|u\|_{L^4}^4+\|\nabla d\|_{L^4}^4\bigr).
\end{aligned}
\end{equation}
\item[(b)] Under the assumptions of Theorem \ref{th:grad P},
\begin{equation}\label{aniso I1 grad P boxed}
\begin{aligned}
I_1&\leq \varepsilon\bigl(\||u||\nabla u|\|_{L^2}^2+\||\nabla d||\nabla^2 d|\|_{L^2}^2+\|\nabla|u|^2\|_{L^2}^2\bigr)\\
&\quad+C (\varepsilon)\,\Bigl\|\bigl\|\|\nabla P(\cdot,t)\|_{L^{p}_{x_1}}\bigr\|_{L^{q}_{x_2}}\Bigr\|_{L^{r}_{x_3}}^{\kappa_2}\|u\|_{L^4}^4.
\end{aligned}
\end{equation}
\item[(c)] Under the assumptions of Theorem \ref{th:d3 P}, for $\frac{3}{k}\leq\gamma\leq\alpha<\frac{1}{k-2}, (\gamma,\alpha)\neq\Bigl(\frac{3}{k},\frac{3}{k}\Bigr)$,
\begin{equation}\label{aniso I1 d3 P boxed}
\begin{aligned}
I_1&\leq \varepsilon\bigl(\||u||\nabla u|\|_{L^2}^2+\||\nabla d||\nabla^2 d|\|_{L^2}^2+\|\nabla|u|^2\|_{L^2}^2\bigr)\\
&\quad+C (\varepsilon)\Bigl(\|u\|_{L^{\bar p}}^{\bar q}+\|\nabla d\|_{L^{\bar p}}^{\bar q}
+\Bigl\|\bigl\|\partial_3P(\cdot,t)\bigr\|_{L^{\gamma}_{x_3}}\Bigr\|_{L^{\alpha}_{x_1x_2}}^{\kappa_3}\Bigr)
\bigl(\|u\|_{L^4}^4+\|\nabla d\|_{L^4}^4\bigr),
\end{aligned}
\end{equation}
where
\begin{equation*}
\bar p=\frac{2(3-k)\gamma}{\gamma-1},\qquad
\bar q=\frac{4\gamma(3-k)}{3\gamma(2-k)+3};
\end{equation*}
at the endpoint $\gamma=\alpha=\frac{3}{k}$, \eqref{aniso I1 d3 P boxed} is replaced by
\begin{equation}\label{aniso I1 d3 P boxed endpoint}
\begin{aligned}
I_1&\leq \varepsilon\bigl(\||u||\nabla u|\|_{L^2}^2+\||\nabla d||\nabla^2 d|\|_{L^2}^2+\|\nabla|u|^2\|_{L^2}^2\bigr)\\
&\quad+C (\varepsilon)\bigl(\|\nabla u\|_{L^2}^2+\|\Delta d\|_{L^2}^2\bigr)
\Bigl\|\bigl\|\partial_3P(\cdot,t)\bigr\|_{L^{\gamma}_{x_3}}\Bigr\|_{L^{\alpha}_{x_1x_2}}^{\frac{1}{3-k}}
\bigl(\|u\|_{L^4}^4+\|\nabla d\|_{L^4}^4\bigr),
\end{aligned}
\end{equation}
where now $\gamma=\alpha=\frac{3}{k}$, and the condition \eqref{contradiction d3 P} (with $\kappa_3=\infty$) is understood as
\begin{equation*}
\bigl\|\|\partial_3P(\cdot,t)\|_{L^{\gamma}_{x_3}}\bigr\|_{L^{\alpha}_{x_1x_2}}\leq C
\end{equation*}
\end{enumerate}
\end{lemma}

\begin{proof}
Since $\nabla \cdot u = 0$, we have $\nabla \cdot (|u|^2 u) = u \cdot \nabla |u|^2$. Integration by parts therefore yields
\begin{equation}\label{eq:split I1}
I_1 = -4 \int_{\mathbb{R}^3} \nabla P \cdot |u|^2 u \, dx = 4 \int_{\mathbb{R}^3} P \nabla \cdot (|u|^2 u) \, dx \leq 4 \int_{\mathbb{R}^3} |P| |u| |\nabla |u|^2| \, dx.
\end{equation}
By Young's inequality, this gives
\begin{equation}\label{eq:I1 basic}
I_1 \leq \varepsilon \|\nabla|u|^2\|_{L^2}^2 + C (\varepsilon) \int_{\mathbb{R}^3} |P|^2 |u|^2 \, dx.
\end{equation}
We first consider the case in which $p,q,r<\infty$. The cases involving infinite exponents can be treated separately by the corresponding endpoint estimates (cf.\ \cite[Lemma 2.4]{LW18}).  Therefore, we assume all exponents to be finite in what follows.
\smallbreak

\textbf{Proof of (a)} We begin with \eqref{eq:I1 basic} and estimate the remaining term $\int_{\mathbb{R}^3}|P|^2|u|^2\,dx$. Applying H\"older's inequality in the $x_1$-, $x_2$- and $x_3$-variables with the triples
\begin{align*}
\Big(p, \frac{2p}{p-2}, 2\Big), \quad \Big(q, \frac{2q}{q-2}, 2\Big), \quad \Big(r, \frac{2r}{r-2}, 2\Big),
\end{align*}
for which $\frac{1}{p}+\frac{p-2}{2p}+\frac{1}{2}=1$ (similarly for $q$ and $r$), and then Lemma \ref{lemma aniso GN I} with $f=P$, we obtain
\begin{align*}
\int_{\mathbb{R}^3} |P|^2 |u|^2 \, dx
&\leq \Bigl\|\bigl\|\|P\|_{L^{p}_{x_1}}\bigr\|_{L^{q}_{x_2}}\Bigr\|_{L^{r}_{x_3}}
\Bigl\|\bigl\|\|P\|_{L^{\frac{2p}{p-2}}_{x_1}}\bigr\|_{L^{\frac{2q}{q-2}}_{x_2}}\Bigr\|_{L^{\frac{2r}{r-2}}_{x_3}}
\|u\|_{L^4}^2 \\
&\leq C \Bigl\|\bigl\|\|P(\cdot,t)\|_{L^{p}_{x_1}}\bigr\|_{L^{q}_{x_2}}\Bigr\|_{L^{r}_{x_3}}
\|\nabla P\|_{L^2}^{\frac{1}{p}+\frac{1}{q}+\frac{1}{r}}
\|P\|_{L^2}^{1-(\frac{1}{p}+\frac{1}{q}+\frac{1}{r})} \|u\|_{L^4}^2.
\end{align*}
By Lemma \ref{lemma pressure estimates},
\begin{align*}
\|P\|_{L^2} \leq C(\|u\|_{L^4}^2 + \|\nabla d\|_{L^4}^2), \qquad
\|\nabla P\|_{L^2} \leq C(\||u||\nabla u|\|_{L^2} + \||\nabla d||\Delta d|\|_{L^2}),
\end{align*}
so that
\begin{align*}
\int_{\mathbb{R}^3} |P|^2 |u|^2 \, dx
\leq& C \Bigl\|\bigl\|\|P(\cdot,t)\|_{L^{p}_{x_1}}\bigr\|_{L^{q}_{x_2}}\Bigr\|_{L^{r}_{x_3}}
\bigl(\||u||\nabla u|\|_{L^2}+\||\nabla d||\nabla^2 d|\|_{L^2}\bigr)^{\frac{1}{p}+\frac{1}{q}+\frac{1}{r}}\nonumber\\
&\times\bigl(\|u\|_{L^4}^2+\|\nabla d\|_{L^4}^2\bigr)^{2-(\frac{1}{p}+\frac{1}{q}+\frac{1}{r})},
\end{align*}
where we have used $\|u\|_{L^4}^2\leq\|u\|_{L^4}^2+\|\nabla d\|_{L^4}^2$ and $\||\nabla d||\Delta d|\|_{L^2}\leq C\||\nabla d||\nabla^2 d|\|_{L^2}$. By the hypotheses of Theorem \ref{th:P},
$0<\frac{1}{p}+\frac{1}{q}+\frac{1}{r}\leq1$, so that $\frac{2}{\frac1p+\frac1q+\frac1r}$ and $\kappa_1=\frac{2}{2-(\frac1p+\frac1q+\frac1r)}$ are finite conjugate exponents. Applying Young's inequality with the above conjugate exponents to the product
\begin{equation*}
\Bigl(\||u||\nabla u|\|_{L^2}+\||\nabla d||\nabla^2 d|\|_{L^2}\Bigr)^{\frac1p+\frac1q+\frac1r}
\Bigl(\|u\|_{L^4}^2+\|\nabla d\|_{L^4}^2\Bigr)^{2-(\frac1p+\frac1q+\frac1r)}
\Bigl\|\bigl\|\|P(\cdot,t)\|_{L^{p}_{x_1}}\bigr\|_{L^{q}_{x_2}}\Bigr\|_{L^{r}_{x_3}},
\end{equation*}
and using the identity $\bigl(2-(\frac1p+\frac1q+\frac1r)\bigr)\kappa_1=2$, we obtain the required estimate for the $L^4$-terms. Combining this with the elementary inequality $(a+b)^2\leq2(a^2+b^2)$, we arrive at
\begin{equation}\label{eq:case a}
\int_{\mathbb{R}^3} |P|^2 |u|^2 \, dx
\leq \varepsilon\bigl(\||u||\nabla u|\|_{L^2}^2+\||\nabla d||\nabla^2 d|\|_{L^2}^2\bigr)
+C (\varepsilon) \Bigl\|\bigl\|\|P(\cdot,t)\|_{L^{p}_{x_1}}\bigr\|_{L^{q}_{x_2}}\Bigr\|_{L^{r}_{x_3}}^{\kappa_1}
\bigl(\|u\|_{L^4}^4+\|\nabla d\|_{L^4}^4\bigr).
\end{equation}
Substituting \eqref{eq:case a}  into \eqref{eq:I1 basic} , we obtain  \eqref{estimate of I_1}. This completes the proof of part (a).
\smallbreak

\textbf{Proof of (b)} We use the left-hand form of \eqref{eq:split I1}, that is
$I_1=-4\int_{\mathbb{R}^3}\nabla P\cdot|u|^2u\,dx$, and apply H\"older's inequality with the quadruples
\begin{align*}
\Big(4, 2p, \frac{2p}{p-1}, 4\Big), \quad \Big(4, 2q, \frac{2q}{q-1}, 4\Big), \quad \Big(4, 2r, \frac{2r}{r-1}, 4\Big)
\end{align*}
in the $x_1$-, $x_2$- and $x_3$-variables, for which $\frac{1}{4}+\frac{1}{2p}+\frac{p-1}{2p}+\frac{1}{4}=1$ (similarly for $q$ and $r$), to get
\begin{align*}
I_1 &\leq C\|\nabla P\|_{L^2}^{\frac{1}{2}}
\Bigl\|\bigl\|\|\nabla P\|_{L^{p}_{x_1}}\bigr\|_{L^{q}_{x_2}}\Bigr\|_{L^{r}_{x_3}}^{\frac{1}{2}}
\Bigl\|\bigl\||u|^2\bigr\|_{L^{\frac{2p}{p-1}}_{x_1}}\Bigr\|_{L^{\frac{2q}{q-1}}_{x_2}}\Bigr\|_{L^{\frac{2r}{r-1}}_{x_3}}
\|u\|_{L^4}.
\end{align*}
Applying Lemma \ref{lemma aniso GN II} with $f=|u|^2$ yields
\begin{align*}
\Bigl\|\bigl\||u|^2\bigr\|_{L^{\frac{2p}{p-1}}_{x_1}}\Bigr\|_{L^{\frac{2q}{q-1}}_{x_2}}\Bigr\|_{L^{\frac{2r}{r-1}}_{x_3}}
&\leq C\|\nabla|u|^2\|_{L^2}^{\frac{1}{2p}+\frac{1}{2q}+\frac{1}{2r}}
\|\,|u|^2\|_{L^2}^{1-(\frac{1}{2p}+\frac{1}{2q}+\frac{1}{2r})}\nonumber\\
&\leq C\|\nabla|u|^2\|_{L^2}^{\frac{1}{2p}+\frac{1}{2q}+\frac{1}{2r}}
\|u\|_{L^4}^{2-(\frac{1}{p}+\frac{1}{q}+\frac{1}{r})},
\end{align*}
which, together with \eqref{grad pressure Ls} (with $s=2$), gives
\begin{align*}
I_1\leq C\bigl(\||u||\nabla u|\|_{L^2}+\||\nabla d||\nabla^2 d|\|_{L^2}\bigr)^{\frac{1}{2}}
\Bigl\|\bigl\|\|\nabla P(\cdot,t)\|_{L^{p}_{x_1}}\bigr\|_{L^{q}_{x_2}}\Bigr\|_{L^{r}_{x_3}}^{\frac{1}{2}}
\|\nabla|u|^2\|_{L^2}^{\frac{1}{2p}+\frac{1}{2q}+\frac{1}{2r}}\|u\|_{L^4}^{3-(\frac{1}{p}+\frac{1}{q}+\frac{1}{r})}.
\end{align*}
By \eqref{def:kappa eq}, the reciprocals of the exponents $\bigl(4,\ \frac{2}{\frac{1}{2p}+\frac{1}{2q}+\frac{1}{2r}},\ 2\kappa_2\bigr)$ sum to one:
\begin{align*}
\frac{1}{4}+\frac{1}{2}\Bigl(\frac{1}{2p}+\frac{1}{2q}+\frac{1}{2r}\Bigr)+\frac{1}{2\kappa_2}=1.
\end{align*}
Moreover, the following identity holds:
\begin{align*}
\bigl(\|u\|_{L^4}^{3-(\frac{1}{p}+\frac{1}{q}+\frac{1}{r})}\bigr)^{2\kappa_2}=\|u\|_{L^4}^4.
\end{align*}
Applying the generalized Young's inequality with these exponents, we obtain
\begin{align}\label{eq:I_1}
I_1 \leq \varepsilon\bigl(\||u||\nabla u|\|_{L^2}^2+\||\nabla d||\nabla^2 d|\|_{L^2}^2+\|\nabla|u|^2\|_{L^2}^2\bigr)
+C (\varepsilon) \Bigl\|\bigl\|\|\nabla P(\cdot,t)\|_{L^{p}_{x_1}}\bigr\|_{L^{q}_{x_2}}\Bigr\|_{L^{r}_{x_3}}^{\kappa_2} \|u\|_{L^4}^4.
\end{align}
Since $0<\frac{1}{2p}+\frac{1}{2q}+\frac{1}{2r}\leq1$ by the hypotheses of Theorem \ref{th:grad P}, all the Young exponents above are finite. Absorbing the dissipation terms into the left-hand side of \eqref{L4 energy combined} proves (b).
\smallbreak

\textbf{Proof of (c)} We begin with \eqref{eq:I1 basic} and estimate the term $\int_{\mathbb{R}^3}|P|^2|u|^2\,dx$. Since only the directional derivative $\partial_3P$ is available, we use the following variant of Lemma \ref{lemma LW trilinear} with respect to the $x_3$-direction,  obtained by interchanging the roles of $x_1$ and $x_3$: for $1\leq \gamma,\alpha,\xi,a,t\leq\infty$, $1<s\leq\infty$ and $0\leq\theta\leq1$,
\begin{equation}\label{trilinear x3}
\begin{aligned}
\Bigl|\int_{\mathbb{R}^3}f\,g\,h\,dx\Bigr|
&\leq C\Bigl\|\bigl\|\partial_3f\bigr\|_{L^{\gamma}_{x_3}}\Bigr\|_{L^{\alpha}_{x_1x_2}}^{\frac{1}{s}}
\Bigl\|\bigl\|\partial_3f\bigr\|_{L^{\gamma}_{x_3}}\Bigr\|_{L^{\theta(s-1)t}_{x_1x_2}}^{\frac{\theta(s-1)}{s}}\\
&\quad\times\Bigl\|\bigl\|f\bigr\|_{L^{\xi}_{x_3}}\Bigr\|_{L^{(1-\theta)(s-1)a}_{x_1x_2}}^{\frac{(1-\theta)(s-1)}{s}}
\|g\|_{L^2}^{\frac{s-1}{s}}\|(\partial_1,\partial_2)g\|_{L^2}^{\frac{1}{s}}
\|h\|_{L^2}^{\frac{s-1}{s}}\|(\partial_1,\partial_2)h\|_{L^2}^{\frac{1}{s}},
\end{aligned}
\end{equation}
provided that
\begin{equation}\label{relations x3}
\frac{1}{a}+\frac1t=\frac{\alpha-1}{\alpha},\qquad
\frac{1}{(s-1)\gamma}+\frac{\theta}{\gamma}=\frac{1-\theta}{\xi(\gamma-1)}.
\end{equation}
Applying \eqref{trilinear x3} with $f=|P|$, $g=|P|$ and $h=|u|^2$, we choose the parameters $\xi,s,\theta,a,t$ so that \eqref{relations x3} holds
\begin{equation}\label{parameters x3}
\xi=(1-\theta)(s-1)a,\qquad
s=\frac{\alpha\gamma+\alpha\xi(\gamma-1)}{\gamma+\alpha\gamma-\alpha},\qquad
\theta=\frac{\alpha-\gamma}{\alpha\xi(\gamma-1)-\gamma+\alpha},
\end{equation}
and
\begin{equation}\label{parameters x3 at}
a=\frac{\gamma+\gamma\alpha-\alpha}{\alpha(\gamma-1)},\qquad
t=\frac{\alpha(\gamma\alpha+\gamma-\alpha)}{\alpha-\gamma}.
\end{equation}
\begin{equation}\label{parameters x3 s}
s=\frac{(4-k)\alpha\gamma}{\gamma+\alpha\gamma-\alpha},
\end{equation}
so that, by \eqref{parameters x3},
\begin{equation}\label{parameters x3 xi}
\xi=\frac{(3-k)\gamma}{\gamma-1}.
\end{equation}
Inserting these into \eqref{trilinear x3} and combining the first two factors on its right-hand side, we obtain
\begin{align}\label{chain d3 P}
\int_{\mathbb{R}^3}|P|^2|u|^2\,dx
&\leq C\Bigl\|\bigl\|\partial_3P\bigr\|_{L^{\gamma}_{x_3}}\Bigr\|_{L^{\alpha}_{x_1x_2}}^{\frac{\alpha\gamma}{s(\gamma+\alpha\gamma-\alpha)}}
\|P\|_{L^{\xi}}^{\frac{(s-1)(\gamma+\alpha\gamma-\alpha)+\gamma-\alpha}{s(\gamma+\alpha\gamma-\alpha)}}\nonumber\\
&\quad\times\|P\|_{L^2}^{\frac{s-1}{s}}\|\nabla P\|_{L^2}^{\frac{1}{s}}
\|u\|_{L^4}^{\frac{2(s-1)}{s}}\|\nabla|u|^2\|_{L^2}^{\frac{1}{s}}.
\end{align}
We now specify the range of parameters for which \eqref{chain d3 P} is obtained from \eqref{trilinear x3}. For $\gamma<\alpha$ (in particular for $\gamma=\frac3k<\alpha$), one has $\theta\in(0,1)$, $t<\infty$ and $1<s<\infty$ in \eqref{parameters x3}--\eqref{parameters x3 at}, so that \eqref{trilinear x3} applies directly and yields \eqref{chain d3 P}. It remains to treat the case $\gamma=\alpha>\frac3k$, in which \eqref{parameters x3}--\eqref{parameters x3 at} give $\theta=0$ and $t=\infty$. Since Lemma \ref{lemma LW trilinear} is stated for $0\leq\theta\leq1$ and $1\leq t\leq\infty$, the choice $\theta=0$ is admissible, and no limiting procedure in $\gamma$ is needed: at $\theta=0$ the second factor on the right-hand side of \eqref{trilinear x3} is raised to the power $\frac{\theta(s-1)}s=0$ and is omitted, so that \eqref{trilinear x3} reads
\begin{equation*}
\Bigl|\int_{\mathbb{R}^3}f\,g\,h\,dx\Bigr|
\leq C\Bigl\|\bigl\|\partial_3f\bigr\|_{L^{\gamma}_{x_3}}\Bigr\|_{L^{\alpha}_{x_1x_2}}^{\frac{1}{s}}
\Bigl\|\bigl\|f\bigr\|_{L^{\xi}_{x_3}}\Bigr\|_{L^{(s-1)a}_{x_1x_2}}^{\frac{s-1}{s}}
\|g\|_{L^2}^{\frac{s-1}{s}}\|(\partial_1,\partial_2)g\|_{L^2}^{\frac{1}{s}}
\|h\|_{L^2}^{\frac{s-1}{s}}\|(\partial_1,\partial_2)h\|_{L^2}^{\frac{1}{s}},
\end{equation*}
while the two relations \eqref{relations x3} reduce to
\begin{equation*}
\frac{1}{a}=\frac{\alpha-1}{\alpha},\qquad
\frac{1}{(s-1)\alpha}=\frac{1}{\xi(\alpha-1)}.
\end{equation*}
At $\gamma=\alpha$, \eqref{parameters x3 s}--\eqref{parameters x3 xi} give $s=4-k$ and $\xi=\frac{(3-k)\alpha}{\alpha-1}$, and the two reduced relations hold with $a=\frac{\alpha}{\alpha-1}$. Applying \eqref{trilinear x3} at $\theta=0$ therefore yields \eqref{chain d3 P} at $\gamma=\alpha$ directly. This dispenses with the limiting procedure $\gamma\to\alpha^-$, so that no uniformity of the constant $C$ in \eqref{trilinear x3} with respect to $\theta\in[0,1]$ is required. In this case the mixed norm $\bigl\|\bigl\|\partial_3P\bigr\|_{L^{\alpha}_{x_3}}\bigr\|_{L^{\alpha}_{x_1x_2}}$ coincides with the isotropic norm $\|\partial_3P\|_{L^{\alpha}(\mathbb {R}^3)}$, and \eqref{chain d3 P} reduces to
\begin{equation*}
\int_{\mathbb {R}^3}|P|^2|u|^2\,dx
\leq C\,\|\partial_3P\|_{L^{\alpha}(\mathbb {R}^3)}^{\frac{1}{4-k}}
\|P\|_{L^{\xi}}^{\frac{3-k}{4-k}}
\|P\|_{L^2}^{\frac{3-k}{4-k}}
\|\nabla P\|_{L^2}^{\frac{1}{4-k}}
\|u\|_{L^4}^{\frac{2(3-k)}{4-k}}
\|\nabla|u|^2\|_{L^2}^{\frac{1}{4-k}}.
\end{equation*}
The subsequent Young and interpolation estimates are identical to those below, with $\lambda_1=\frac{k\alpha-3}{2(3-k)\alpha}\in(0,1)$. By Lemma \ref{lemma pressure estimates}, $\|P\|_{L^2}\leq C(\|u\|_{L^4}^2+\|\nabla d\|_{L^4}^2)$ and $\|\nabla P\|_{L^2}\leq C(\||u||\nabla u|\|_{L^2}+\||\nabla d||\nabla^2 d|\|_{L^2})$, hence Young's inequality with exponent $s>1$ gives
\begin{align}\label{chain d3 P young}
\int_{\mathbb{R}^3}|P|^2|u|^2\,dx
&\leq \varepsilon\Bigl(\||u||\nabla u|\|_{L^2}^2+\||\nabla d||\nabla^2 d|\|_{L^2}^2+\|\nabla|u|^2\|_{L^2}^2\Bigr)\nonumber\\
&\quad+C (\varepsilon)\Bigl\|\bigl\|\partial_3P\bigr\|_{L^{\gamma}_{x_3}}\Bigr\|_{L^{\alpha}_{x_1x_2}}^{\frac{\alpha\gamma}{(s-1)(\gamma+\alpha\gamma-\alpha)}}
\|P\|_{L^{\xi}}^{\frac{(s-1)(\gamma+\alpha\gamma-\alpha)+\gamma-\alpha}{(s-1)(\gamma+\alpha\gamma-\alpha)}}
\bigl(\|u\|_{L^4}^4+\|\nabla d\|_{L^4}^4\bigr),
\end{align}
where we have used
$\bigl(\|u\|_{L^4}^2+\|\nabla d\|_{L^4}^2\bigr)\|u\|_{L^4}^2\leq C\bigl(\|u\|_{L^4}^4+\|\nabla d\|_{L^4}^4\bigr)$. By \eqref{parameters x3 s}, $(s-1)(\gamma+\alpha\gamma-\alpha)=(3-k)\alpha\gamma-\gamma+\alpha$, so \eqref{chain d3 P young} becomes
\begin{equation}\label{chain d3 P reduced}
\begin{aligned}
\int_{\mathbb{R}^3}|P|^2|u|^2\,dx
&\leq \varepsilon\Bigl(\||u||\nabla u|\|_{L^2}^2+\||\nabla d||\nabla^2 d|\|_{L^2}^2+\|\nabla|u|^2\|_{L^2}^2\Bigr)\\
&\quad+C (\varepsilon)\Bigl\|\bigl\|\partial_3P(\cdot,t)\bigr\|_{L^{\gamma}_{x_3}}\Bigr\|_{L^{\alpha}_{x_1x_2}}^{\frac{\alpha\gamma}{(3-k)\alpha\gamma-\gamma+\alpha}}
\|P\|_{L^{\xi}}^{\frac{(3-k)\alpha\gamma}{(3-k)\alpha\gamma-\gamma+\alpha}}
\bigl(\|u\|_{L^4}^4+\|\nabla d\|_{L^4}^4\bigr).
\end{aligned}
\end{equation}
By Lemma \ref{lemma pressure estimates} applied with $s=\xi$,
\begin{equation}\label{P Lxi}
\|P\|_{L^{\xi}}\leq C\bigl(\|u\|_{L^{2\xi}}^2+\|\nabla d\|_{L^{2\xi}}^2\bigr)
=C\bigl(\|u\|_{L^{\bar p}}^2+\|\nabla d\|_{L^{\bar p}}^2\bigr),\qquad
\bar p=2\xi=\frac{2(3-k)\gamma}{\gamma-1}.
\end{equation}
Inserting \eqref{P Lxi} into \eqref{chain d3 P reduced} and setting
\begin{align*}
\lambda_1=\frac{k\alpha\gamma-\alpha-2\gamma}{2\bigl((3-k)\alpha\gamma-\gamma+\alpha\bigr)},\qquad
\lambda_2=1-\lambda_1=\frac{3\alpha\bigl(\gamma(2-k)+1\bigr)}{2\bigl((3-k)\alpha\gamma-\gamma+\alpha\bigr)},
\end{align*}
we get
\begin{align*}
\int_{\mathbb{R}^3}|P|^2|u|^2\,dx
\leq& \varepsilon\Bigl(\||u||\nabla u|\|_{L^2}^2+\||\nabla d||\nabla^2 d|\|_{L^2}^2+\|\nabla|u|^2\|_{L^2}^2\Bigr)\nonumber\\
&+C (\varepsilon) \Bigl\|\bigl\|\partial_3P\bigr\|_{L^{\gamma}_{x_3}}\Bigr\|_{L^{\alpha}_{x_1x_2}}^{\kappa_3\lambda_1}
\bigl(\|u\|_{L^{\bar p}}^2+\|\nabla d\|_{L^{\bar p}}^2\bigr)^{\frac{\bar q\lambda_2}{2}}
\bigl(\|u\|_{L^4}^4+\|\nabla d\|_{L^4}^4\bigr),
\end{align*}
where we have used the identities
\begin{align*}
\frac{\alpha\gamma}{(3-k)\alpha\gamma-\gamma+\alpha}=\kappa_3\lambda_1,\qquad
\frac{(3-k)\alpha\gamma}{(3-k)\alpha\gamma-\gamma+\alpha}=\frac{\bar q\lambda_2}{2},
\end{align*}
which follow from \eqref{def:kappa eq} and the definition of $\bar q$ in Lemma \ref{lemma:I1}\,(c). For $\frac{3}{k}\leq\gamma\leq\alpha<\frac{1}{k-2}$ with $(\gamma,\alpha)\neq(\frac{3}{k},\frac{3}{k})$ one has $0<\lambda_1<1$ and $\lambda_2=1-\lambda_1\in(0,1)$, and  weighted Young's inequality yields
\begin{align*}
\Bigl\|\bigl\|\partial_3P\bigr\|_{L^{\gamma}_{x_3}}\Bigr\|_{L^{\alpha}_{x_1x_2}}^{\kappa_3\lambda_1}
\bigl(\|u\|_{L^{\bar p}}^2+\|\nabla d\|_{L^{\bar p}}^2\bigr)^{\frac{\bar q\lambda_2}{2}}
\leq \Bigl\|\bigl\|\partial_3P\bigr\|_{L^{\gamma}_{x_3}}\Bigr\|_{L^{\alpha}_{x_1x_2}}^{\kappa_3}
+\bigl(\|u\|_{L^{\bar p}}^2+\|\nabla d\|_{L^{\bar p}}^2\bigr)^{\frac{\bar q}{2}}.
\end{align*}
Since $\bar q>0$, there exists a constant $C>0$, depending only on
$\bar q$, such that
\begin{align*}
\bigl(\|u\|_{L^{\bar p}}^2+\|\nabla d\|_{L^{\bar p}}^2\bigr)^{\frac{\bar q}{2}}
\leq C\bigl(\|u\|_{L^{\bar p}}^{\bar q}+\|\nabla d\|_{L^{\bar p}}^{\bar q}\bigr).
\end{align*}
Combining the last two displays with \eqref{eq:I1 basic} and absorbing the dissipation terms into the left-hand side of \eqref{L4 energy combined} completes the proof of (c) in the non-endpoint case $\frac{3}{k}<\gamma\leq\alpha<\frac{1}{k-2}$.
\smallbreak

At the endpoint $\gamma=\alpha=\frac{3}{k}$ we have $\lambda_1=0$, $\lambda_2=1$ and $\xi=3$, while $\frac{\alpha\gamma}{(3-k)\alpha\gamma-\gamma+\alpha}=\frac1{3-k}$ and the second exponent in \eqref{chain d3 P reduced} equals $1$. Hence \eqref{chain d3 P reduced} reduces to
\begin{align}
\int_{\mathbb{R}^3}|P|^2|u|^2\,dx
&\leq \varepsilon\Bigl(\||u||\nabla u|\|_{L^2}^2+\||\nabla d||\nabla^2 d|\|_{L^2}^2+\|\nabla|u|^2\|_{L^2}^2\Bigr)\nonumber\\
&\quad+C (\varepsilon)\Bigl\|\bigl\|\partial_3P(\cdot,t)\bigr\|_{L^{\gamma}_{x_3}}\Bigr\|_{L^{\alpha}_{x_1x_2}}^{\frac{1}{3-k}}
\|P\|_{L^3}\bigl(\|u\|_{L^4}^4+\|\nabla d\|_{L^4}^4\bigr).
\end{align}
By Lemma \ref{lemma pressure estimates} with $s=3$ and the Sobolev embeddings
$\|u\|_{L^6}\leq C\|\nabla u\|_{L^2}$, $\|\nabla d\|_{L^6}\leq C\|\Delta d\|_{L^2}$,
\begin{align*}
\|P\|_{L^3}\leq C\bigl(\|u\|_{L^6}^2+\|\nabla d\|_{L^6}^2\bigr)
\leq C\bigl(\|\nabla u\|_{L^2}^2+\|\Delta d\|_{L^2}^2\bigr),
\end{align*}
Combining the non-endpoint bound derived above with the endpoint estimate and \eqref{eq:I1 basic}, we obtain
\begin{equation}\label{aniso I1}
\begin{aligned}
I_1 &\leq \varepsilon\bigl(\||u||\nabla u|\|_{L^2}^2 + \||\nabla d||\nabla^2 d|\|_{L^2}^2 + \|\nabla|u|^2\|_{L^2}^2\bigr) \\
&\quad + C (\varepsilon)
\begin{cases}
\bigl(\|\nabla u\|_{L^2}^2 + \|\Delta d\|_{L^2}^2\bigr) \Bigl\|\bigl\|\partial_3P(\cdot,t)\bigr\|_{L^{\gamma}_{x_3}}\Bigr\|_{L^{\alpha}_{x_1x_2}}^{\frac{1}{3-k}} \bigl(\|u\|_{L^4}^4 + \|\nabla d\|_{L^4}^4\bigr), & \text{if } \alpha = \gamma = \frac{3}{k}, \\
\Bigl(\|u\|_{L^{\bar p}}^{\bar q}\!+\!\|\nabla d\|_{L^{\bar p}}^{\bar q}\!+\! \Bigl\|\bigl\|\partial_3P(\cdot,t)\bigr\|_{L^{\gamma}_{x_3}}\Bigr\|_{L^{\alpha}_{x_1x_2}}^{\kappa_3}\Bigr) \bigl(\|u\|_{L^4}^4\!+\!\|\nabla d\|_{L^4}^4\bigr), & \text{if } \frac{3}{k} < \gamma \leq \alpha < \frac{1}{k-2}.
\end{cases}
\end{aligned}
\end{equation}
which is exactly the estimate \eqref{aniso I1 d3 P boxed} stated in the lemma. This completes the proof of Lemma \ref{lemma:I1}.
\end{proof}
\smallbreak

To estimate $I_2$,  we apply H\"older's inequality, Young's inequality, and Lemma \ref{lemma besov interp} to obtain
\begin{align}\label{estimate of I_2}
I_2&\leq C\int_{\mathbb{R}^3}|\nabla d|^2|\nabla|u|^2||u|\,dx
+C\int_{\mathbb{R}^3}|\nabla d|^2|u|^2|\nabla u|\,dx\nonumber\\
&\leq C\|\nabla d\|_{L^8}^2\|\nabla|u|^2\|_{L^2}\|u\|_{L^4}
+C\|\nabla d\|_{L^8}^2\|u\|_{L^4}\||u||\nabla u|\|_{L^2}\nonumber\\
&\leq \varepsilon\bigl(\|\nabla|u|^2\|_{L^2}^2+\||u||\nabla u|\|_{L^2}^2\bigr)
+C (\varepsilon)\|u\|_{L^4}^2\|\nabla d\|_{L^8}^4\nonumber\\
&\leq \varepsilon\bigl(\|\nabla|u|^2\|_{L^2}^2+\||u||\nabla u|\|_{L^2}^2\bigr)
+C (\varepsilon)\|u\|_{L^4}^2\|\nabla d\|_{\dot {B}^0_{\infty,\infty}}\|\nabla\Delta d\|_{L^2}\nonumber\\
&\leq \varepsilon\bigl(\|\nabla|u|^2\|_{L^2}^2+\||u||\nabla u|\|_{L^2}^2+\|\nabla\Delta d\|_{L^2}^2\bigr)
+C (\varepsilon)\|\nabla d\|_{\dot {B}^0_{\infty,\infty}}^2\|u\|_{L^4}^4.
\end{align}

To estimate $I_3$, by the divergence-free condition and integration by parts, we obtain
\begin{align}\label{estimate of I_3}
I_3&=-4\int_{\mathbb{R}^3}\nabla((u\cdot\nabla)d)\cdot |\nabla d|^2\nabla d\,dx\nonumber\\
&=-4\int_{\mathbb{R}^3}(\nabla u\cdot\nabla d+u\cdot\nabla\nabla d)\cdot |\nabla d|^2\nabla d\,dx\nonumber\\
&\leq C\int_{\mathbb{R}^3}|u||\nabla d|^2|\nabla|\nabla d|^2|\,dx
+C\int_{\mathbb{R}^3}|u||\nabla d|^3|\nabla^2 d|\,dx\nonumber\\
&\leq C\|u\|_{L^4}\|\nabla d\|_{L^8}^2\|\nabla|\nabla d|^2\|_{L^2}
+C\|u\|_{L^4}\|\nabla d\|_{L^8}^2\||\nabla d||\nabla^2 d|\|_{L^2}\nonumber\\
&\leq \varepsilon\bigl(\|\nabla|\nabla d|^2\|_{L^2}^2+\||\nabla d||\nabla^2 d|\|_{L^2}^2\bigr)
+C (\varepsilon)\|u\|_{L^4}^2\|\nabla d\|_{L^8}^4\nonumber\\
&\leq \varepsilon\bigl(\|\nabla|\nabla d|^2\|_{L^2}^2+\||\nabla d||\nabla^2 d|\|_{L^2}^2\bigr)
+C (\varepsilon)\|u\|_{L^4}^2\|\nabla d\|_{\dot {B}^0_{\infty,\infty}}\|\nabla\Delta d\|_{L^2}\nonumber\\
&\leq \varepsilon\bigl(\|\nabla|\nabla d|^2\|_{L^2}^2+\||\nabla d||\nabla^2 d|\|_{L^2}^2+\|\nabla\Delta d\|_{L^2}^2\bigr)
+C (\varepsilon)\|\nabla d\|_{\dot {B}^0_{\infty,\infty}}^2\|u\|_{L^4}^4.
\end{align}

To estimate $I_4$,  applying the product rule and using the identity $d\cdot\partial_{i}d=0$, we obtain
\begin{align}\label{estimate of I_4}
I_4&=4\int_{\mathbb{R}^3} \big(\nabla|\nabla d|^2\otimes d+
|\nabla d|^2\nabla d\big)\cdot |\nabla d|^2\nabla d\,dx\nonumber\\
&\leq C\int_{\mathbb{R}^3}|\nabla d|^6\,dx\nonumber\\
&\leq C\|\nabla d\|_{L^4}^2\|\nabla d\|_{L^8}^4\nonumber\\
&\leq C\|\nabla d\|_{\dot {B}^0_{\infty,\infty}}\|\nabla\Delta d\|_{L^2}\|\nabla d\|_{L^4}^2\nonumber\\
&\leq \varepsilon\|\nabla\Delta d\|_{L^2}^2
+C (\varepsilon)\|\nabla d\|_{\dot {B}^0_{\infty,\infty}}^2\|\nabla d\|_{L^4}^4.
\end{align}

To estimate $I_5$, integrating by parts and using the identity $(d\times\Delta d)\cdot\Delta d=0$, we obtain
\begin{align}\label{estimate of I_5}
I_5&=-4\int_{\mathbb{R}^3}\nabla(d\times\Delta d)\cdot |\nabla d|^2\nabla d\,dx\nonumber\\
&=4\int_{\mathbb{R}^3}(d\times\Delta d)\cdot\nabla\cdot(|\nabla d|^2\nabla d)\,dx\nonumber\\
&\leq C\int_{\mathbb{R}^3}|\Delta d||\nabla|\nabla d|^2||\nabla d|\,dx\nonumber\\
&\leq C\|\nabla d\|_{L^4}\|\Delta d\|_{L^4}\|\nabla|\nabla d|^2\|_{L^2}\nonumber\\
&\leq \varepsilon\|\nabla|\nabla d|^2\|_{L^2}^2
+ C (\varepsilon)\|\nabla d\|_{L^4}^2\|\Delta d\|_{L^4}^2\nonumber\\
&\leq \varepsilon(\|\nabla|\nabla d|^2\|_{L^2}^2
+\|\nabla\Delta d\|_{L^2}^2)
+C (\varepsilon)\|\nabla d\|_{\dot B^0_{\infty,\infty}}^2\|\nabla d\|_{L^4}^4,
\end{align}

To estimate $I_6$ and $I_7$, we use H\"older's inequality, $|d|=1$, \eqref{key interp 2} in Lemma \ref{lemma besov interp} and the boundedness of $\|(V,\nabla V)\|_{L^\infty}$ to obtain
\begin{align}\label{estimate of I_6}
I_6&\leq4\Big{|}\int_{\mathbb{R}^3}\big(\nabla d\times(V\cdot\nabla d+\nabla\times d)+ d\times(\nabla V\cdot\nabla d + V\cdot\nabla^2 d+\nabla\times\nabla d)\big) \cdot |\nabla d|^2\nabla d \, dx\Big{|} \nonumber\\
&\leq C(\|(V,\nabla V)\|_{L^\infty} +1) (\|\nabla d\|_{L^2}\|\nabla d\|_{L^8}^4+\| d\|_{L^\infty}\|\nabla d\|_{L^4}^4+\| d\|_{L^\infty}\|\nabla d\|_{L^4}^2 \| |\nabla d| |\nabla^2 d| \|_{L^2})\nonumber\\
&\leq \varepsilon\| |\nabla d| |\nabla^2 d| \|_{L^2}^2 + C (\varepsilon) (\|\nabla d\|_{L^8}^4+\|\nabla d\|_{L^4}^4)\nonumber\\
&\leq \varepsilon\| |\nabla d| |\nabla^2 d| \|_{L^2}^2 + C (\varepsilon) (\|\nabla d\|_{\dot {B}^0_{\infty,\infty}}\|\nabla\Delta d\|_{L^2}+\|\nabla d\|_{L^4}^4)\nonumber\\
&\leq \varepsilon(\| |\nabla d| |\nabla^2 d| \|_{L^2}^2 +\|\nabla\Delta d\|_{L^2}^2)+C (\varepsilon)(\|\nabla d\|_{\dot {B}^0_{\infty,\infty}}^2+\|\nabla d\|_{L^4}^4);
\end{align}
\begin{align}\label{estimate of I_7}
I_7&\leq4\Big{|}\int_{\mathbb{R}^3}\big(\nabla d\times (d\times(V\cdot\nabla d+\nabla\times d))+ d\times \nabla d\times(V\cdot\nabla d+\nabla\times d)\nonumber\\
&\quad+d\times d\times(\nabla V\cdot\nabla d+V\cdot\nabla^2 d+\nabla\times \nabla d)\big)\cdot |\nabla d|^2\nabla d \, dx\Big{|}\nonumber\\
&\leq C(\|(V,\nabla V)\|_{L^\infty} +1) (\| d\|_{L^\infty}\|\nabla d\|_{L^2}\|\nabla d\|_{L^8}^4+\| d\|_{L^\infty}\|\nabla d\|_{L^4}^4\nonumber\\
&\quad+\| d\|_{L^\infty}\|\nabla d\|_{L^4}^2 \| |\nabla d| |\nabla^2 d| \|_{L^2})\nonumber\\
&\leq \varepsilon\| |\nabla d| |\nabla^2 d| \|_{L^2}^2 + C (\varepsilon) (\|\nabla d\|_{L^8}^4+\|\nabla d\|_{L^4}^4)\nonumber\\
&\leq \varepsilon(\| |\nabla d| |\nabla^2 d| \|_{L^2}^2 +\|\nabla\Delta d\|_{L^2}^2)+C (\varepsilon)(\|\nabla d\|_{\dot {B}^0_{\infty,\infty}}^2+\|\nabla d\|_{L^4}^4).
\end{align}

\smallbreak

Combining the estimates for $I_1$ in Lemma \ref{lemma:I1} and $I_2$--$I_7$ in \eqref{estimate of I_2}--\eqref{estimate of I_7} with the $L^4$-energy identity \eqref{L4 energy combined}, and absorbing the terms with sufficiently small coefficients into the corresponding dissipative terms, we arrive at the following differential inequality for the $L^4$ energy:
\begin{equation}\label{L4 closed unabsorbed}
\begin{aligned}
&\frac{d}{dt}\Bigl(\|u(t)\|_{L^4}^4+\|\nabla d(t)\|_{L^4}^4\Bigr)
+ (2-c(\varepsilon))\|\nabla|u|^2\|_{L^2}^2 + (4-c(\varepsilon))\||u||\nabla u|\|_{L^2}^2 \\
&\quad+ (2-c(\varepsilon))\|\nabla|\nabla d|^2\|_{L^2}^2 + (4-c(\varepsilon))\||\nabla d||\nabla^2 d|\|_{L^2}^2 \\
&\quad\leq C (\varepsilon)\Bigl(1+\|\nabla d\|_{\dot {B}^0_{\infty,\infty}}^2+\mathcal{Y}(t)\Bigr)
\Bigl(\|u\|_{L^4}^4+\|\nabla d\|_{L^4}^4+1\Bigr) +c(\varepsilon)\|\nabla\Delta d\|_{L^2}^2.
\end{aligned}
\end{equation}
where the pressure-dependent factor $\mathcal{Y}(t)$ is given according to the three theorems:
\begin{align*}
\mathcal{Y}(t):=
\begin{cases}
\Bigl\|\bigl\|\|P(\cdot,t)\|_{L^{p}_{x_1}}\bigr\|_{L^{q}_{x_2}}\Bigr\|_{L^{r}_{x_3}}^{\kappa_1},
& \text{with } \kappa_1=\frac{2}{2-\bigl(\frac{1}{p}+\frac{1}{q}+\frac{1}{r}\bigr)},\\
\Bigl\|\bigl\|\|\nabla P(\cdot,t)\|_{L^{p}_{x_1}}\bigr\|_{L^{q}_{x_2}}\Bigr\|_{L^{r}_{x_3}}^{\kappa_2},
& \text{with } \kappa_2=\frac{2}{3-\bigl(\frac{1}{p}+\frac{1}{q}+\frac{1}{r}\bigr)}\\
\|u(t)\|_{L^{\bar p}}^{\bar q}+\|\nabla d(t)\|_{L^{\bar p}}^{\bar q}
+\Bigl\|\bigl\|\partial_3P(\cdot,t)\bigr\|_{L^{\gamma}_{x_3}}\Bigr\|_{L^{\alpha}_{x_1x_2}}^{\kappa_3},
& \text{with } \kappa_3=\frac{2\alpha\gamma}{k\alpha\gamma-\alpha-2\gamma},\ \frac{3}{k}<\gamma\leq\alpha<\frac{1}{k-2},\\
\bigl(\|\nabla u(t)\|_{L^2}^2+\|\Delta d(t)\|_{L^2}^2\bigr)
\Bigl\|\bigl\|\partial_3P(\cdot,t)\bigr\|_{L^{\gamma}_{x_3}}\Bigr\|_{L^{\alpha}_{x_1x_2}}^{\frac1{3-k}},
& \text{with } \gamma=\alpha=\frac{3}{k},\ k\in[2,3).
\end{cases}
\end{align*}

It is worth noting that the higher-order term $c(\varepsilon)\|\nabla\Delta d\|_{L^2}^2$ on the right-hand side of \eqref{L4 closed unabsorbed} cannot be absorbed into the dissipative terms on its left-hand side. Consequently, the $L^4$-energy estimate cannot be closed independently. To overcome this difficulty, we combine it with an $H^1\times H^2$ energy estimate, which provides the additional dissipation required to control this term.

\subsection*{Step 2: Lower-order energy estimates}
Taking the $L^2$-inner product of the gradient of the momentum equation with $\nabla u$, and integrating
by parts, gives
\begin{align}\label{l2 bound of nabla u}
\frac{1}{2}\frac{d}{dt}\|\nabla u\|_{L^2}^2  + \|\Delta u\|_{L^2}^2 = -\int_{\mathbb{R}^3}\nabla(u\cdot\nabla u)\nabla u\,dx - \int_{\mathbb{R}^3}\nabla\bigl(\nabla\cdot(\nabla d\odot\nabla d)\bigr)\nabla u\,dx .
\end{align}
Likewise, applying $\Delta$ to the magnetization equation and testing with $\Delta d$  yields
\begin{align}\label{l2 bound of delta d}
\frac{1}{2}\frac{d}{dt} \|\Delta d\|_{L^2}^2& + \|\nabla\Delta d\|_{L^2}^2=- \int_{\mathbb{R}^3} \Delta (u \cdot \nabla d) \cdot \Delta d \,dx + \int_{\mathbb{R}^3} \Delta (|\nabla d|^2 d) \cdot \Delta d \,dx \nonumber\\
&-\int_{\mathbb{R}^3}\Delta (d\times\Delta d)\cdot\Delta d \,dx - \int_{\mathbb{R}^3}\Delta (d\times(V\cdot\nabla d+\nabla\times d))\cdot\Delta d \,dx\nonumber\\
&-\int_{\mathbb{R}^3}\Delta (d\times d\times(V\cdot\nabla d+\nabla\times d))\cdot\Delta d \,dx.
\end{align}
Adding \eqref{l2 bound of nabla u} and \eqref{l2 bound of delta d}, we obtain
\begin{align}\label{l2 bound of nabla u and delta d}
\frac{1}{2}&\frac{d}{dt}\bigl(\|\nabla u\|_{L^2}^2 + \|\Delta d\|_{L^2}^2\bigr) + \bigl(\|\Delta u\|_{L^2}^2 + \|\nabla\Delta d\|_{L^2}^2\bigr)\nonumber\\
&=-\int_{\mathbb{R}^3}\nabla(u\cdot\nabla u)\nabla u\,dx - \int_{\mathbb{R}^3}\nabla\bigl(\nabla\cdot(\nabla d\odot\nabla d)\bigr)\nabla u\,dx \nonumber\\
&\quad- \int_{\mathbb{R}^3} \Delta (u \cdot \nabla d) \cdot \Delta d \,dx + \int_{\mathbb{R}^3} \Delta (|\nabla d|^2 d) \cdot \Delta d\,dx-\int_{\mathbb{R}^3}\Delta (d\times\Delta d)\cdot\Delta d \,dx\nonumber\\
&\quad- \int_{\mathbb{R}^3}\Delta (d\times(V\cdot\nabla d+\nabla\times d))\cdot\Delta d \,dx-\int_{\mathbb{R}^3}\Delta (d\times d\times(V\cdot\nabla d+\nabla\times d))\cdot\Delta d \,dx\nonumber\\
&:=J_1+J_2+J_3+J_4+J_5+J_6+J_7.
\end{align}

To estimate $J_1$, we apply Young's inequality with the fixed coefficient $\frac{1}{4}$  instead of $\varepsilon$, so that the remaining term can be absorbed by the corresponding dissipation in the $L^4$-energy estimate:
\begin{align}\label{estimate of J_1}
J_1&\leq \||u||\nabla u|\|_{L^2}\|\Delta u\|_{L^2}
\leq \frac{1}{4}\|\Delta u\|_{L^2}^2+\||u||\nabla u|\|_{L^2}^2.
\end{align}

To estimate  $J_2$ and $J_3$,  we make use of \eqref{super-critical term}, the divergence-free condition, and the Sobolev--Besov interpolation inequality. This yields the following estimates, respectively:
\begin{align}\label{estimate of J_2}
J_2 &= \int_{\mathbb{R}^3}\nabla\cdot(\nabla d\odot\nabla d)\Delta u\,dx \nonumber\\
&= \int_{\mathbb{R}^3}\Delta d\cdot\nabla d\Delta u\,dx + \int_{\mathbb{R}^3}\frac{1}{2}\nabla(|\nabla d|^2)\Delta u\,dx \nonumber\\
&\leq C\|\Delta d\|_{L^4}\|\nabla d\|_{L^4}\|\Delta u\|_{L^2} \nonumber\\
&\leq \varepsilon\|\Delta u\|_{L^2}^2 + C (\varepsilon)(\|\Delta d\|_{L^4}^2\|\nabla d\|_{L^4}^2) \nonumber\\
&\leq \varepsilon\|\Delta u\|_{L^2}^2 + C (\varepsilon)(\|\nabla d\|_{\dot {B}^0_{\infty,\infty}}\|\nabla\Delta d\|_{L^2}\|\nabla d\|_{L^4}^2) \nonumber\\
&\leq \varepsilon(\|\Delta u\|_{L^2}^2 + \|\nabla\Delta d\|_{L^2}^2) + C (\varepsilon)(\|\nabla d\|_{\dot {B}^0_{\infty,\infty}}^2\|\nabla d\|_{L^4}^4);
\end{align}
\begin{align}\label{estimate of J_3}
J_3 &= -\int_{\mathbb{R}^3}\Delta(u\cdot\nabla d)\Delta d\,dx \nonumber\\
&= -\int_{\mathbb{R}^3}\Delta u\cdot\nabla d\Delta d\,dx -2\int_{\mathbb{R}^3}\nabla u\cdot\nabla\nabla d\Delta d\,dx - \int_{\mathbb{R}^3}u\cdot\nabla\Delta d\Delta d\,dx \nonumber\\
&\leq C\|\Delta u\|_{L^2}\|\Delta d\|_{L^4}\|\nabla d\|_{L^4} + C\|\nabla u\|_{L^2}\|\Delta d\|_{L^4}^2 \nonumber\\
&\leq \varepsilon\|\Delta u\|_{L^2}^2 + C (\varepsilon)(\|\Delta d\|_{L^4}^2\|\nabla d\|_{L^4}^2) + C (\varepsilon)(\|\nabla u\|_{L^2}\|\nabla d\|_{\dot {B}^0_{\infty,\infty}}\|\nabla\Delta d\|_{L^2}) \nonumber\\
&\leq \varepsilon(\|\Delta u\|_{L^2}^2 + \|\nabla\Delta d\|_{L^2}^2) + C (\varepsilon)\|\nabla d\|_{\dot {B}^0_{\infty,\infty}}^2(\|\nabla u\|_{L^2}^2+\|\nabla d\|_{L^4}^4).
\end{align}

To estimate $J_4$,  we use the identities $|d|=1$ and $\Delta d\cdot d = -|\nabla d|^2$, the product rule, integration
by parts and interpolation to obtain
\begin{align}\label{estimate of J_4}
J_4 &= \int_{\mathbb{R}^3} \Delta (|\nabla d|^2 d) \cdot \Delta d \, dx \nonumber\\
&= -2\int_{\mathbb{R}^3}|\nabla^2 d|^2|\nabla d|^2\,dx
-2\int_{\mathbb{R}^3}(\nabla d\cdot\nabla\Delta d)|\nabla d|^2\,dx \nonumber\\
&\quad +2\int_{\mathbb{R}^3}(\nabla|\nabla d|^2\cdot\nabla d)\cdot\Delta d\,dx
+\int_{\mathbb{R}^3}|\nabla d|^2|\Delta d|^2\,dx \nonumber\\
&\leq 2\int_{\mathbb{R}^3}|\nabla d|^3|\nabla\Delta d|\,dx
+4\int_{\mathbb{R}^3}|\nabla d|^2|\nabla^2 d||\Delta d|\,dx
+\int_{\mathbb{R}^3}|\nabla d|^2|\Delta d|^2\,dx \nonumber\\
&\leq 2\|\nabla d\|_{L^4}\|\Delta d\|_{L^4}\|\nabla\Delta d\|_{L^2}
+C\|\Delta d\|_{L^4}^2\|\Delta d\|_{L^2}
+\|\nabla d\|_{L^4}^2\|\Delta d\|_{L^4}^2 \nonumber\\
&\leq C\|\nabla d\|_{L^4}\|\nabla d\|_{\dot {B}^0_{\infty,\infty}}^{\frac{1}{2}}\|\nabla\Delta d\|_{L^2}^{\frac{3}{2}}
+C\|\nabla d\|_{\dot {B}^0_{\infty,\infty}}\|\nabla\Delta d\|_{L^2}\|\Delta d\|_{L^2} \nonumber\\
&\quad +C\|\nabla d\|_{L^4}^2\|\nabla d\|_{\dot {B}^0_{\infty,\infty}}\|\nabla\Delta d\|_{L^2} \nonumber\\
&\leq \varepsilon\|\nabla\Delta d\|_{L^2}^2
+C (\varepsilon)\|\nabla d\|_{\dot {B}^0_{\infty,\infty}}^2\bigl(\|\nabla d\|_{L^4}^4+\|\Delta d\|_{L^2}^2\bigr).
\end{align}

To estimate $J_5$, the highest-order term vanishes owing to the cancellation identity
\begin{equation*}
\int_{\mathbb{R}^3} (d\times\nabla \Delta d)\cdot\nabla\Delta d \,dx=0.
\end{equation*}
Thus by H\"{o}lder's inequality and the interpolation, we obtain
\begin{align}\label{estimate of J_5}
J_5 &=-\int_{\mathbb{R}^3}\Delta (d\times\Delta d)\cdot\Delta d \,dx\nonumber\\
&=\int_{\mathbb{R}^3} \nabla(d\times\Delta d)\cdot\nabla\Delta d \,dx\nonumber\\
&\leq \| \nabla d \|_{L^4}\| \Delta d\|_{L^4} \|\nabla\Delta d\|_{L^2} \nonumber\\
&\leq \varepsilon\|\nabla\Delta d\|_{L^2}^2 + C (\varepsilon)(\|\nabla d\|_{L^4}^2 \|\Delta d\|_{L^4}^2)\nonumber\\
&\leq \varepsilon\|\nabla\Delta d\|_{L^2}^2 + C (\varepsilon)(\|\nabla\Delta d\|_{L^2}\|\nabla d\|_{\dot {B}_{\infty,\infty}^0} \|\nabla d\|_{L^4}^2) \nonumber\\
&\leq \varepsilon\|\nabla\Delta d\|_{L^2}^2 + C (\varepsilon)(\|\nabla d\|_{\dot {B}^0_{\infty,\infty}}^2\|\nabla d\|_{L^4}^4).
\end{align}

To estimate $J_6$ and $J_7$,  we use the inequality \eqref{besov interp eq} with $f = \nabla d$,  the constraint $|d| = 1$, and the basic energy inequality \eqref{basic energy} to obtain the following bounds
\begin{align}\label{estimate of J_6}
J_6 &=\int_{\mathbb{R}^3}\nabla (d\times(V\cdot\nabla d+\nabla\times d))\cdot\nabla\Delta d \,dx\nonumber\\
&=\int_{\mathbb{R}^3}\big(\nabla d \times(V\cdot\nabla d+\nabla\times d)+d\times(\nabla V\cdot\nabla d+V\cdot\nabla^2 d +\nabla\times \nabla d)\big)\cdot\nabla\Delta d \,dx\nonumber\\
&\leq C(\|(V,\nabla V)\|_{L^\infty} +1) (\|\nabla d\|_{L^4}^2+\|\nabla d\|_{L^2}+\|\Delta d \|_{L^2})\|\nabla\Delta d\|_{L^2}\nonumber\\
&\leq\varepsilon\|\nabla\Delta d\|_{L^2}^2+ C (\varepsilon)(\|\nabla d\|_{L^4}^4+\|\Delta d\|_{L^2}^2+1);
\end{align}
\begin{align}\label{estimate of J_7}
J_7 &=\int_{\mathbb{R}^3}\nabla (d\times d\times(V\cdot\nabla d+\nabla\times d))\cdot\nabla\Delta d \,dx\nonumber\\
&=\int_{\mathbb{R}^3}\big(\nabla d\times (d\times(V\cdot\nabla d+\nabla\times d))+ d\times \nabla d\times(V\cdot\nabla d+\nabla\times d)\nonumber\\
&\quad+d\times d\times(\nabla V\cdot\nabla d+V\cdot\nabla^2 d+\nabla\times \nabla d)\big)\cdot\nabla\Delta d \,dx\nonumber\\
&\leq C(\|(V,\nabla V)\|_{L^\infty} +1) (\|\nabla d\|_{L^4}^2+\|\nabla d\|_{L^2}+\|\Delta d \|_{L^2})\|\nabla\Delta d\|_{L^2}\nonumber\\
&\leq\varepsilon\|\nabla\Delta d\|_{L^2}^2+ C (\varepsilon)(\|\nabla d\|_{L^4}^4+\|\Delta d\|_{L^2}^2+1).
\end{align}

Combining \eqref{estimate of J_1}--\eqref{estimate of J_7} with \eqref{l2 bound of nabla u and delta d}, and absorbing all the small multiples of the dissipative terms $\|\Delta u\|_{L^2}^2$ and $\|\nabla\Delta d\|_{L^2}^2$ on the right-hand side into the left-hand side, we obtain
\begin{align}\label{l2 of nabla u and delta d}
&\frac{d}{dt}\bigl(\|\nabla u\|_{L^2}^2 + \|\Delta d\|_{L^2}^2\bigr)
+ (\frac{3}{4}-c(\varepsilon))\|\Delta u\|_{L^2}^2 + (1-c(\varepsilon))\|\nabla\Delta d\|_{L^2}^2 \nonumber\\
&\quad \leq \||u||\nabla u|\|_{L^2}^2
+ C (\varepsilon)(\|\nabla d\|_{\dot {B}^0_{\infty,\infty}}^2+1)\bigl(\|\nabla u\|_{L^2}^2 + \|\nabla d\|_{L^4}^4 +  \|\Delta d\|_{L^2}^2 + 1\bigr).
\end{align}

Adding \eqref{L4 closed unabsorbed} and \eqref{l2 of nabla u and delta d}, we obtain the following coupled energy inequality:
\begin{equation}\label{l4 estimates of u and nabla d and l2 of nabla u and delta d}
\begin{aligned}
&\frac{d}{dt}\bigl(\|u\|_{L^4}^4 + \|\nabla u\|_{L^2}^2 + \|\nabla d\|_{L^4}^4 + \|\Delta d\|_{L^2}^2\bigr)
+ (2-c(\varepsilon))\|\nabla|u|^2\|_{L^2}^2 + (3-c(\varepsilon))\||u||\nabla u|\|_{L^2}^2 \\
&\quad + (2-c(\varepsilon))\|\nabla|\nabla d|^2\|_{L^2}^2 + (4-c(\varepsilon))\||\nabla d||\nabla^2 d|\|_{L^2}^2
+ (\frac{3}{4}-c(\varepsilon))\|\Delta u\|_{L^2}^2 + (1-c(\varepsilon))\|\nabla\Delta d\|_{L^2}^2 \\
&\quad \leq C (\varepsilon)\Bigl(1 + \|\nabla d\|_{\dot {B}^0_{\infty,\infty}}^2 + \mathcal{Y}(t)\Bigr)
\Bigl(\|u\|_{L^4}^4 + \|\nabla u\|_{L^2}^2 + \|\nabla d\|_{L^4}^4 + \|\Delta d\|_{L^2}^2 + 1\Bigr).
\end{aligned}
\end{equation}
Denote
\begin{equation*}
E(t) := \|u(t) \|_{L^4}^4 + \|\nabla d(t) \|_{L^4}^4 + \|\nabla u(t) \|_{L^2}^2 + \|\Delta d(t) \|_{L^2}^2.
\end{equation*}
Choosing $\varepsilon>0$ sufficiently small and dropping the nonnegative dissipative terms on the left-hand side of \eqref{l4 estimates of u and nabla d and l2 of nabla u and delta d}, we obtain
\begin{equation}\label{Et}
\frac{d}{dt}E(t) \leq C\Bigl(1 + \|\nabla d\|_{\dot {B}^0_{\infty,\infty}}^2 + \mathcal{Y}(t)\Bigr)\bigl(E(t) + 1\bigr),
\end{equation}
where the pressure-dependent factor $\mathcal{Y}(t)$ is defined according to the respective assumptions of Theorems \ref{th:P}--\ref{th:d3 P}, as specified after \eqref{L4 closed unabsorbed}.
\smallbreak

In Theorems \ref{th:P} and \ref{th:grad P}, respectively,
\begin{equation*}
\mathcal{Y}(t)
=\Bigl\|\bigl\|\|P(\cdot,t)\|_{L^{p}_{x_1}}\bigr\|_{L^{q}_{x_2}}\Bigr\|_{L^{r}_{x_3}}^{\kappa_1}
\qquad\text{and}\qquad
\mathcal{Y}(t)
=\Bigl\|\bigl\|\|\nabla P(\cdot,t)\|_{L^{p}_{x_1}}\bigr\|_{L^{q}_{x_2}}\Bigr\|_{L^{r}_{x_3}}^{\kappa_2},
\end{equation*}
and the contradiction assumptions \eqref{contradiction P} and \eqref{contradiction grad P} give, in the two cases respectively,
\begin{equation*}
\int_0^{T_{*}}\Bigl(1+\|\nabla d(t)\|_{\dot {B}^0_{\infty,\infty}}^2+\mathcal Y(t)\Bigr)\,dt
\leq T_{*}+M_0.
\end{equation*}

In Theorem \ref{th:d3 P}, by \eqref{contradiction d3 P} and $\frac{3}{k}<\gamma\leq\alpha<\frac{1}{k-2}$,
\begin{equation*}
\int_0^{T_{*}}\Bigl(1+\|\nabla d(t)\|_{\dot {B}^0_{\infty,\infty}}^2 +\Bigl\|\bigl\|\partial_3P(\cdot,t)\bigr\|_{L^{\gamma}_{x_3}}\Bigr\|_{L^{\alpha}_{x_1x_2}}^{\kappa_3}\Bigr)\,dt
\leq T_{*}+M_0;
\end{equation*}
while for the terms $\|u\|_{L^{\bar p}}^{\bar q}+\|\nabla d\|_{L^{\bar p}}^{\bar q}$, the Gagliardo--Nirenberg inequality and \eqref{basic energy} imply
\begin{align*}
\|u\|_{L^{\bar p}}^{\bar q}\le C\|u\|_{L^2}^{\bar q(1-\theta)}\|\nabla u\|_{L^2}^{\theta \bar q}
=C\|u\|_{L^2}^{\bar q(1-\theta)}\|\nabla u\|_{L^2}^{2}\le C\|\nabla u\|_{L^2}^{2}.
\end{align*}
Integrating the resulting inequality with respect to time yields
\begin{align*}
\int_0^{T_*}
\|u(t)\|_{L^{\bar p}}^{\bar q}\,dt
\leq C,
\end{align*}
where $\theta=\frac32-\frac3{\bar p}$, and by the definitions of $\bar p,\bar q$ in Lemma \ref{lemma:I1}\,(c),
\begin{equation*}
\theta \bar q=\Bigl(\frac32-\frac{3}{\bar p}\Bigr)\bar q=2.
\end{equation*}
For the magnetization term, we use the Gagliardo--Nirenberg inequality. Since $\frac{3}{k}<\gamma\le\alpha<\frac{1}{k-2}$ gives $2<\bar p<6$, one has $\theta\in(0,1)$. Using $\theta\bar q=2$ and the bound $\|\nabla^2 d\|_{L^2}\le C\|\Delta d\|_{L^2}$, we obtain
\begin{equation}\label{grad d Lbarp closed}
\|\nabla d\|_{L^{\bar p}}^{\bar q}
\le C\|\nabla d\|_{L^2}^{\bar q(1-\theta)}\|\nabla^2 d\|_{L^2}^{\theta\bar q}
\le C\|\nabla d\|_{L^2}^{\bar q(1-\theta)}\|\Delta d\|_{L^2}^{2}
\le C\|\Delta d\|_{L^2}^{2},
\end{equation}
where the last inequality follows from $\|\nabla d\|_{L^2}\le C_0$. By \eqref{identity d cross Delta d},
\begin{equation}\label{grad d Lbarp split}
\|\nabla d\|_{L^{\bar p}}^{\bar q}
\le C\bigl(\|d\times\Delta d\|_{L^2}^2+\|\nabla d\|_{L^4}^4\bigr),
\end{equation}
whence, by \eqref{basic energy} and \eqref{contradiction d3 P},
\begin{equation}\label{grad d Lbarp integrable}
\int_0^{T_*}\|\nabla d(t)\|_{L^{\bar p}}^{\bar q}\,dt
\le C\int_0^{T_*}\bigl(\|d\times\Delta d\|_{L^2}^2+\|\nabla d\|_{L^4}^4\bigr)\,dt
\le C.
\end{equation}

At the endpoint $\gamma=\alpha=\frac{3}{k}$, the fourth case of the
definition of $\mathcal Y(t)$ displayed after \eqref{L4 closed unabsorbed}
and the endpoint form of \eqref{contradiction d3 P} give
\begin{equation*}
\mathcal Y(t)
=\bigl(\|\nabla u(t)\|_{L^2}^2+\|\Delta d(t)\|_{L^2}^2\bigr)
\Bigl\|\bigl\|\partial_3P(\cdot,t)\bigr\|_{L^{\gamma}_{x_3}}\Bigr\|_{L^{\alpha}_{x_1x_2}}^{\frac{1}{3-k}}
\le M_0^{\frac{1}{3-k}}\bigl(\|\nabla u\|_{L^2}^2+\|\Delta d\|_{L^2}^2\bigr).
\end{equation*}
By \eqref{identity d cross Delta d},
$\|\Delta d\|_{L^2}^2=\|d\times\Delta d\|_{L^2}^2+\|\nabla d\|_{L^4}^4$.
Integrating and using \eqref{basic energy} together with the contradiction assumption in the endpoint case
$\int_0^{T_*}\|\nabla d\|_{\dot B^0_{\infty,\infty}}^2\,dt\le M_0$ and
$\int_0^{T_*}\|\nabla d\|_{L^4}^4\,dt\le M_0$, we obtain
\begin{equation*}
\int_0^{T_{*}}\Bigl(\|\nabla u(t)\|_{L^2}^2+\|\Delta d(t)\|_{L^2}^2\Bigr)
\Bigl\|\bigl\|\partial_3P(\cdot,t)\bigr\|_{L^{\gamma}_{x_3}}\Bigr\|_{L^{\alpha}_{x_1x_2}}^{\frac{1}{3-k}}\,dt
\le C\int_0^{T_*}\bigl(\|\nabla u\|_{L^2}^2+\|d\times\Delta d\|_{L^2}^2+\|\nabla d\|_{L^4}^4\bigr)\,dt
\le C.
\end{equation*}
Consequently, in all cases there exists a positive constant $C$, depending only on $u_0$, $d_0$, $V$, $T_{*}$ and $M_0$, such that
\begin{equation}\label{coefficient integrable}
\int_0^{T_{*}}\Bigl(1+\|\nabla d(t)\|_{\dot {B}^0_{\infty,\infty}}^2+\mathcal Y(t)\Bigr)dt\leq C.
\end{equation}
Having established the time integrability of $\mathcal{Y}(t)$ in all admissible cases, we are now in a position to close the coupled lower-order energy estimate. Applying Gronwall's inequality to \eqref{Et} on $[0,t]$ for any $0<t<T_{*}$ and  using \eqref{coefficient integrable}, we obtain
\begin{equation*}
E(t)\leq\bigl(E(0)+1\bigr)
\exp\Bigl\{C\int_0^t\Bigl(1+\|\nabla d(s)\|_{\dot {B}^0_{\infty,\infty}}^2+\mathcal Y(s)\Bigr)ds\Bigr\}\leq C.
\end{equation*}
Consequently, we obtain the following uniform lower-order energy estimate:
\begin{equation}\label{L4H2 bound}
\sup_{0\leq t<T_{*}}\Bigl(\|u(t)\|_{L^4}^4+\|\nabla d(t)\|_{L^4}^4+\|\nabla u(t)\|_{L^2}^2+\|\Delta d(t)\|_{L^2}^2\Bigr)\leq C.
\end{equation}

\subsection*{Step 3: Higher-order energy estimates and continuation of the solution}
We establish uniform-in-time $L^2$ bounds for $\nabla \Delta u$ and $\Delta^2 d$. Applying $\nabla \Delta$ to the momentum equation, testing
with $\nabla \Delta u$, and integrating by parts, we obtain
\begin{align}\label{l2 bound of nabla delta u}
\frac{1}{2} \frac{d}{dt}\|\nabla\Delta u\|_{L^2}^2 + \|\Delta^2 u\|_{L^2}^2 =- \int_{\mathbb{R}^3} \nabla \Delta (u \cdot \nabla u) \cdot \nabla \Delta u \, dx - \int_{\mathbb{R}^3} \nabla \Delta (\nabla d \cdot \Delta d) \cdot \nabla \Delta u \, dx .
\end{align}
Similarly, applying $\Delta^2$ to the magnetization equation and testing with $\Delta^2 d$ gives
\begin{align}\label{l2 bound of nabla delta^2 d}
\frac{1}{2}&\frac{d}{dt} \|\Delta^2 d\|_{L^2}^2 + \|\nabla \Delta^2 d\|_{L^2}^2\nonumber\\
&=-\int_{\mathbb{R}^3} \Delta^2 (u \cdot \nabla d) \cdot \Delta^2 d \, dx + \int_{\mathbb{R}^3} \Delta^2 (|\nabla d|^2 d) \cdot \Delta^2 d \, dx \nonumber\\
&\quad-\int_{\mathbb{R}^3} \Delta^2 (d\times\Delta d) \cdot \Delta^2 d  \,dx- \int_{\mathbb{R}^3} \Delta^2 (d\times(V\cdot\nabla d+\nabla\times d)) \cdot \Delta^2 d \,dx\nonumber\\
&\quad-\int_{\mathbb{R}^3}\Delta^2 (d\times d\times(V\cdot\nabla d+\nabla\times d))\cdot\Delta^2 d \,dx .
\end{align}
Combining \eqref{l2 bound of nabla delta u}--\eqref{l2 bound of nabla delta^2 d} yields
\begin{align}\label{l2 bound of nabla delta u and delta^2 d}
\frac{1}{2}&\frac{d}{dt} (\|\nabla\Delta u\|_{L^2}^2 + \|\Delta^2 d\|_{L^2}^2) + \|\Delta^2 u\|_{L^2}^2 + \|\nabla \Delta^2 d\|_{L^2}^2 \nonumber\\
&=- \int_{\mathbb{R}^3} \nabla \Delta (u \cdot \nabla u) \cdot \nabla \Delta u \, dx - \int_{\mathbb{R}^3} \nabla \Delta (\nabla d \cdot \Delta d) \cdot \nabla \Delta u \, dx \nonumber\\
&\quad-\int_{\mathbb{R}^3} \Delta^2 (u \cdot \nabla d) \cdot \Delta^2 d \, dx + \int_{\mathbb{R}^3} \Delta^2 (|\nabla d|^2 d) \cdot \Delta^2 d \, dx \nonumber\\
&\quad-\int_{\mathbb{R}^3} \Delta^2 (d\times\Delta d) \cdot \Delta^2 d  \,dx- \int_{\mathbb{R}^3} \Delta^2 (d\times(V\cdot\nabla d+\nabla\times d)) \cdot \Delta^2 d \,dx\nonumber\\
&\quad-\int_{\mathbb{R}^3}\Delta^2 (d\times d\times(V\cdot\nabla d+\nabla\times d))\cdot\Delta^2 d \,dx\nonumber\\
&:=K_1 + K_2 + K_3 + K_4 + K_5 + K_6 + K_7.
\end{align}
We now turn to the estimates of $K_1$--$K_7$.
\smallskip

To estimate $K_1$, the transport contribution vanishes owing to the divergence-free condition, we use the commutator
estimate in Lemma \ref{lemma Product and commutator estimates}, the Gagliardo--Nirenberg interpolation and Young's inequality to obtain
\begin{align}\label{estimate of K_1}
K_1 &= - \int_{\mathbb{R}^3} [\nabla \Delta, u \cdot \nabla] u \cdot \nabla \Delta u \,dx \nonumber\\
&\leq \|[\nabla \Delta, u \cdot \nabla] u\|_{L^{\frac{4}{3}}} \|\nabla \Delta u\|_{L^4} \nonumber\\
&\leq C (\|\nabla u\|_{L^2} \|\nabla\Delta u\|_{L^4} + \|\nabla\Delta u\|_{L^4} \|\nabla u\|_{L^2}) \|\nabla\Delta u\|_{L^4} \nonumber\\
&\leq C \|\nabla u\|_{L^2} \|\nabla\Delta u\|_{L^4}^2 \nonumber\\
&\leq C \|\nabla u\|_{L^2} \|\nabla u\|_{L^2}^{\frac{1}{6}} \|\Delta^2 u\|_{L^2}^{\frac{11}{6}} \nonumber\\
&\leq\varepsilon\|\Delta^2 u\|_{L^2}^2+ C (\varepsilon)\|\nabla u\|_{L^2}^{14}.
\end{align}
Here we have used the interpolation inequality
\begin{align*}
\|\nabla \Delta u\|_{L^4} \leq C \|\nabla u\|_{L^2}^{\frac{1}{12}} \|\Delta^2 u\|_{L^2}^{\frac{11}{12}}.
\end{align*}

To estimate $K_2$ and $K_3$, the product and commutator estimates in Lemma \ref{lemma Product and commutator estimates}, together with $|d|=1$ yield the following estimates:
\begin{align}\label{estimate of K_2}
K_2 & \leq \| \Delta(\nabla d \Delta d) \|_{L^2} \| \Delta^2 u \|_{L^2} \nonumber\\
&\leq (\|\nabla d\|_{L^4} \| \Delta^2 d\|_{L^4} + \|\nabla \Delta d\|_{L^4} \| \Delta d\|_{L^4}) \| \Delta^2 u \|_{L^2} \nonumber\\
&\leq  \varepsilon\|\Delta^2 u\|_{L^2}^2+C (\varepsilon)(\|\nabla d\|_{L^4}^2 \| \Delta^2 d\|_{L^4}^2+\| \Delta d\|_{L^4}^2\|\nabla \Delta d\|_{L^4}^2)   \nonumber\\
&\leq  \varepsilon\|\Delta^2 u\|_{L^2}^2+C (\varepsilon)(\|d\|_{L^\infty} \| \Delta d\|_{L^2}^{\frac{7}{6}} \| \nabla \Delta^2 d\|_{L^2}^{\frac{11}{6}}+\| \Delta d\|_{L^2}^{\frac{7}{3}} \| \nabla \Delta^2 d\|_{L^2}^{\frac{5}{3}}) \nonumber\\
&\leq  \varepsilon(\|\Delta^2 u \|_{L^2}^2+\|\nabla \Delta^2 d \|_{L^2}^2)+C (\varepsilon)\| \Delta d \|_{L^2}^{14};
\end{align}
\begin{align}\label{estimate of K_3}
K_3 &= - \int_{\mathbb{R}^3} [\Delta^2, u \cdot \nabla] d \cdot \Delta^2 d \,dx \nonumber\\
&\leq \|[\Delta^2, u \cdot \nabla] d\|_{L^{\frac{4}{3}}} \| \Delta^2 d \|_{L^4} \nonumber\\
&\leq (\|\nabla u\|_{L^2} \| \Delta^2 d \|_{L^4} + \|\nabla d\|_{L^4} \| \Delta^2 u \|_{L^2}) \| \Delta^2 d \|_{L^4} \nonumber\\
&\leq \varepsilon\| \Delta^2 u \|_{L^2}^2+C (\varepsilon)(\|\nabla u\|_{L^2} \| \Delta^2 d \|_{L^4}^2+\|\nabla d\|_{L^4}^2 \| \Delta^2 d \|_{L^4}^2)  \nonumber\\
&\leq \varepsilon\| \Delta^2 u \|_{L^2}^2+ C (\varepsilon)(\|\nabla u\|_{L^2} \| \Delta d \|_{L^2}^{\frac{1}{6}} \| \nabla \Delta^2 d \|_{L^2}^{\frac{11}{6}}+\|d\|_{L^\infty} \| \Delta d \|_{L^2}^{\frac{7}{6}} \| \nabla \Delta^2 d \|_{L^2}^{\frac{11}{6}}) \nonumber\\
&\leq \varepsilon(\| \Delta^2 u \|_{L^2}^2+\| \nabla \Delta^2 d \|_{L^2}^2) + C (\varepsilon)(\|\nabla u\|_{L^2}^{12} \| \Delta d \|_{L^2}^2+\| \Delta d \|_{L^2}^{14}) \nonumber\\
&\leq \varepsilon(\| \Delta^2 u \|_{L^2}^2+\| \nabla \Delta^2 d \|_{L^2}^2+\|\nabla u\|_{L^2}^{14}) + C (\varepsilon)\| \Delta d \|_{L^2}^{14},
\end{align}
where we have used the following Gagliardo--Nirenberg inequalities:
\begin{align*}
&\|\nabla d\|_{L^4} \leq C \|d\|_{L^\infty}^{\frac{1}{2}} \|\Delta d\|_{L^2}^{\frac{1}{2}}, \quad\quad\quad \|\Delta d\|_{L^4} \leq C \|\Delta d\|_{L^2}^{\frac{3}{4}} \|\nabla \Delta^2 d\|_{L^2}^{\frac{1}{4}}, \\
&\|\nabla \Delta d\|_{L^4} \leq C \|\Delta d\|_{L^2}^{\frac{5}{12}} \|\nabla \Delta^2 d\|_{L^2}^{\frac{7}{12}}, \quad \|\Delta^2 d\|_{L^4} \leq C \|\Delta d\|_{L^2}^{\frac{1}{12}} \|\nabla \Delta^2 d\|_{L^2}^{\frac{11}{12}}.
\end{align*}

To estimate $K_4$ and $K_5$, we use the facts $|\nabla d|^2=-d\cdot\Delta d$ and $\int_{\mathbb{R}^3}  (d\times  \nabla\Delta^2 d) \cdot  \nabla\Delta^2 d  \,dx=0$ and the product estimate  in Lemma \ref{lemma Product and commutator estimates} to obtain
\begin{align}\label{estimate of K_4}
K_4 & = -\int_{\mathbb{R}^3} \nabla \Delta(|\nabla d|^2 d) \cdot \nabla \Delta^2 d \, dx \nonumber\\
&\leq \| \nabla \Delta(|\nabla d|^2 d) \|_{L^2} \| \nabla \Delta^2 d \|_{L^2} \nonumber\\
&\leq C( \| \nabla \Delta(|\nabla d|^2) d \|_{L^2} + \| |\nabla d|^2 \nabla \Delta d \|_{L^2}) \| \nabla \Delta^2 d \|_{L^2} \nonumber\\
&\leq C( \| d \|_{L^\infty}\| \nabla d \|_{L^4} \| \Delta^2 d \|_{L^4}  +\| d \|_{L^\infty} \| \Delta d \|_{L^4} \| \nabla \Delta d \|_{L^4} ) \| \nabla \Delta^2 d \|_{L^2} \nonumber\\
&\leq C( \| \Delta d \|_{L^2}^{\frac{7}{12}} \| \nabla \Delta^2 d \|_{L^2}^{\frac{11}{12}} + \| \Delta d \|_{L^2}^{\frac{7}{6}} \| \nabla \Delta^2 d \|_{L^2}^{\frac{5}{6}}) \| \nabla \Delta^2 d \|_{L^2} \nonumber\\
&\leq  \varepsilon\| \nabla \Delta^2 d \|_{L^2}^2+C (\varepsilon)\| \Delta d \|_{L^2}^{14};
\end{align}
\begin{align}\label{estimate of K_5}
K_5&=\int_{\mathbb{R}^3}  \nabla\Delta (d\times\Delta d) \cdot  \nabla\Delta^2 d  \,dx\nonumber\\
&\leq  C\int \left(
|\nabla^2d||\nabla^3d|
+|\nabla d||\nabla^4d|
\right)
|\nabla\Delta^2d|\,dx\nonumber\\
&\leq C(\|\nabla d\|_{L^4}\|\nabla^4 d\|_{L^4}+\|\nabla^2 d\|_{L^4}\|\nabla\Delta d\|_{L^4})\|\nabla\Delta^2 d\|_{L^2}\nonumber\\
&\leq C( \| \Delta d \|_{L^2}^{\frac{7}{12}} \| \nabla \Delta^2 d \|_{L^2}^{\frac{11}{12}} + \| \Delta d \|_{L^2}^{\frac{7}{6}} \| \nabla \Delta^2 d \|_{L^2}^{\frac{5}{6}}) \| \nabla \Delta^2 d \|_{L^2} \nonumber\\
&\leq\varepsilon\| \nabla \Delta^2 d \|_{L^2}^2 +C (\varepsilon)\| \Delta d \|_{L^2}^{14}.
\end{align}

To estimate  $K_6$ and $K_7$, we can use the same procedure as in the estimates of $J_6$ and $J_7$  to obtain
\begin{align}\label{estimate of K_6}
K_6&=- \int_{\mathbb{R}^3} \Delta^2 (d\times(V\cdot\nabla d+\nabla\times d)) \cdot \Delta^2 d \,dx\nonumber\\
&=\int_{\mathbb{R}^3} \nabla\Delta (d\times(V\cdot\nabla d+\nabla\times d)) \cdot \nabla\Delta^2 d \,dx\nonumber\\
&=\int_{\mathbb{R}^3}\big(\nabla\Delta d \times (V \cdot \nabla d + \nabla \times d) + 3\Delta d \times (\nabla V \cdot \nabla d + V \cdot \Delta d + \nabla \times \nabla d) \nonumber\\
&\quad + 3\nabla d \times (\Delta V \cdot \nabla d + 2\nabla V \cdot \Delta d + V \cdot \nabla \Delta d + \nabla \times \Delta d) \nonumber\\
&\quad + d \times (\nabla\Delta V \cdot \nabla d + 3\Delta V \cdot \Delta d + 3\nabla V \cdot \nabla\Delta d + V \cdot \Delta^2 d + \nabla \times \nabla\Delta d)\big)\cdot \nabla\Delta^2 d \,dx\nonumber\\
&\leq C(\|(V,\nabla V,\Delta V,\nabla\Delta V)\|_{L^\infty} + 1) \big(\|\nabla d\|_{L^4}\|\nabla\Delta d\|_{L^4} + \|\nabla d\|_{L^4}\|\Delta d\|_{L^4}  + \|\Delta d\|_{L^4}^2 \nonumber\\
&\quad   + \|\nabla d\|_{L^4}^2  + \|d\|_{L^\infty}(\|\nabla d\|_{L^4}^2 +\|\Delta d\|_{L^4}^2 +\|\nabla\Delta d\|_{L^2}+\|\Delta^2 d\|_{L^2})\big) \|\nabla\Delta^2 d\|_{L^2} \nonumber\\
&\leq C\|\nabla\Delta^2 d\|_{L^2} \big(\| \Delta d \|_{L^2}^{\frac{11}{12}} \| \nabla \Delta^2 d \|_{L^2}^{\frac{7}{12}}+\| \Delta d \|_{L^2}^{\frac{5}{4}} \| \nabla \Delta^2 d \|_{L^2}^{\frac{1}{4}}+\| \Delta d \|_{L^2}^{\frac{2}{3}} \| \nabla \Delta^2 d \|_{L^2}^{\frac{1}{2}} \nonumber\\
&\quad+\| \Delta d \|_{L^2}+\|\Delta d\|_{L^2}^{\frac{2}{3}} \|\nabla \Delta^2 d\|_{L^2}^{\frac{1}{3}}+\|\Delta d\|_{L^2}^{\frac{1}{3}} \|\nabla \Delta^2 d\|_{L^2}^{\frac{2}{3}}\big)\nonumber\\
&\leq \varepsilon\| \nabla \Delta^2 d \|_{L^2}^2+C (\varepsilon)(\| \Delta d \|_{L^2}^{\frac{22}{5}}+\| \Delta d \|_{L^2}^{\frac{10}{3}}+\| \Delta d \|_{L^2}^{\frac{8}{3}}+\| \Delta d \|_{L^2}^2);
\end{align}
\begin{align}\label{estimate of K_7}
K_7&=\int_{\mathbb{R}^3} \nabla\Delta \big(d\times d\times(V\cdot\nabla d+\nabla\times d)\big)\cdot \nabla\Delta^2 d \,dx\nonumber\\
&=\int_{\mathbb{R}^3}\big[\nabla\Delta d\times (d\times(V\cdot\nabla d+\nabla\times d))+3\Delta d\times \nabla(d\times(V\cdot\nabla d+\nabla\times d))\nonumber\\
&\quad+3\nabla d\times \Delta(d\times(V\cdot\nabla d+\nabla\times d))+d\times\nabla\Delta(d\times(V\cdot\nabla d+\nabla\times d))\big]\cdot\nabla\Delta^2 d \,dx\nonumber\\
&\leq C \big(\|(V,\nabla V,\Delta V,\nabla\Delta V)\|_{L^\infty} + 1\big) \big(\|\nabla d\|_{L^4}\|\nabla\Delta d\|_{L^4}+ \|\nabla d\|_{L^6}^2\|\Delta d\|_{L^6} + \|\nabla d\|_{L^4} \|\Delta d\|_{L^4}  \nonumber\\
&\quad+\|\nabla d\|_{L^4}^2+\|\Delta d\|_{L^4}^2+\|\nabla d\|_{L^6}^3+ \|d\|_{L^\infty}\|\nabla d\|_{L^4}^2 +\|d\|_{L^\infty}\|\Delta d\|_{L^4}^2 \nonumber\\
&\quad+ \|d\|_{L^\infty}\|\nabla\Delta d\|_{L^2}+\|d\|_{L^\infty}\|\Delta^2 d\|_{L^2}\big)\|\nabla\Delta^2 d\|_{L^2} \nonumber\\
&\leq C\big(\|\nabla d\|_{L^4}\|\nabla\Delta d\|_{L^4} +\|\Delta d\|_{L^2}^2 \|\nabla\Delta d\|_{L^2} + \|\nabla d\|_{L^4} \|\Delta d\|_{L^4} \nonumber\\
&\quad+\|\Delta d\|_{L^2}^3+ \|\nabla d\|_{L^4}^2+\|\Delta d\|_{L^4}^2 + \|\nabla\Delta d\|_{L^2}+\|\Delta^2 d\|_{L^2}\big)\|\nabla\Delta^2 d\|_{L^2}  \nonumber\\
&\leq C\|\nabla\Delta^2 d\|_{L^2} \big(\| \Delta d \|_{L^2}^{\frac{11}{12}} \| \nabla \Delta^2 d \|_{L^2}^{\frac{7}{12}}+\| \Delta d \|_{L^2}^{\frac{5}{4}} \| \nabla \Delta^2 d \|_{L^2}^{\frac{1}{4}}+\| \Delta d \|_{L^2}^{\frac{8}{3}} \| \nabla \Delta^2 d \|_{L^2}^{\frac{1}{3}}\nonumber\\
&\quad+\| \Delta d \|_{L^2}^{\frac{2}{3}} \| \nabla \Delta^2 d \|_{L^2}^{\frac{1}{2}}+\| \Delta d \|_{L^2}^3+\| \Delta d \|_{L^2}+\|\Delta d\|_{L^2}^{\frac{2}{3}} \|\nabla \Delta^2 d\|_{L^2}^{\frac{1}{3}}+\|\Delta d\|_{L^2}^{\frac{1}{3}} \|\nabla \Delta^2 d\|_{L^2}^{\frac{2}{3}}\big)\nonumber\\
&\leq \varepsilon\| \nabla \Delta^2 d \|_{L^2}^2+C (\varepsilon)(\| \Delta d \|_{L^2}^8+\| \Delta d \|_{L^2}^6+\| \Delta d \|_{L^2}^{\frac{22}{5}}+\| \Delta d \|_{L^2}^{\frac{10}{3}}+\| \Delta d \|_{L^2}^{\frac{8}{3}}+\| \Delta d \|_{L^2}^2).
\end{align}
Here we have used the following Gagliardo--Nirenberg inequalities and Sobolev embeddings:
\begin{align*}
&\|\nabla \Delta d\|_{L^2} \leq C \|\Delta d\|_{L^2}^{\frac{2}{3}} \|\nabla \Delta^2 d\|_{L^2}^{\frac{1}{3}}, \quad \|\Delta^2 d\|_{L^2} \leq C \|\Delta d\|_{L^2}^{\frac{1}{3}} \|\nabla \Delta^2 d\|_{L^2}^{\frac{2}{3}}, \\
&\|\nabla d\|_{L^6}\leq C \| \Delta d \|_{L^2}, \qquad\qquad\qquad \|\Delta d\|_{L^6} \leq C \| \nabla\Delta d \|_{L^2}.
\end{align*}
Substituting \eqref{estimate of K_1}--\eqref{estimate of K_7} into \eqref{l2 bound of nabla delta u and delta^2 d}, and absorbing all the small multiples of the dissipative terms $\|\Delta^2 u\|_{L^2}^2$ and $\|\nabla\Delta^2 d\|_{L^2}^2$ on the right-hand side into the left-hand side, we obtain
\begin{align}\label{l2 bound of nabla d7}
&\frac{d}{dt}\bigl(\|\nabla\Delta u(t)\|_{L^2}^2+\|\Delta^2 d(t)\|_{L^2}^2\bigr)
+(1-c(\varepsilon))\|\Delta^2 u(t)\|_{L^2}^2+(1-c(\varepsilon))\|\nabla\Delta^2 d(t)\|_{L^2}^2\nonumber\\
&\leq C (\varepsilon)\Bigl(\|\nabla u\|_{L^2}^{14}+\|\Delta d\|_{L^2}^{14}
+\|\Delta d\|_{L^2}^{8}+\|\Delta d\|_{L^2}^{6}
+\|\Delta d\|_{L^2}^{\frac{22}{5}}+\|\Delta d\|_{L^2}^{\frac{10}{3}}
+\|\Delta d\|_{L^2}^{\frac{8}{3}}+\|\Delta d\|_{L^2}^{2}\Bigr).
\end{align}
We choose $\varepsilon>0$ sufficiently small so that the coefficients $1-c(\varepsilon)$  on the left-hand side of \eqref{l2 bound of nabla d7} are positive. Since $x^{\beta}\leq 1+x^{14}$ for all $x\ge0$ and $2\leq\beta\leq14$, each power of $\|\Delta d\|_{L^2}$ appearing on the right-hand side of \eqref{l2 bound of nabla d7} is bounded by $C\bigl(1+\|\Delta d\|_{L^2}^{14}\bigr)$. On the other hand, the lower-order bound \eqref{L4H2 bound} yields
\begin{equation*}
\|\nabla u(t)\|_{L^2}^{14}+\|\Delta d(t)\|_{L^2}^{14}\leq C
\qquad\text{for all }0\leq t<T_{*},
\end{equation*}
so that \eqref{l2 bound of nabla d7} reduces to the closed differential
inequality
\begin{equation}\label{H3H4 closed}
\frac{d}{dt}\bigl(\|\nabla\Delta u(t)\|_{L^2}^2+\|\Delta^2 d(t)\|_{L^2}^2\bigr)
+\|\Delta^2 u(t)\|_{L^2}^2+\|\nabla\Delta^2 d(t)\|_{L^2}^2\leq C,
\end{equation}
where $C>0$ depends only on $u_0$, $d_0$, $V$, $T_{*}$ and $M_0$. Integrating \eqref{H3H4 closed} over the time interval $[0,t]$, with $0<t<T_{*}$, we obtain
\begin{align*}
&\|\nabla\Delta u(t)\|_{L^2}^2+\|\Delta^2 d(t)\|_{L^2}^2
+\int_0^{t}\Bigl(\|\Delta^2 u(s)\|_{L^2}^2+\|\nabla\Delta^2 d(s)\|_{L^2}^2\Bigr)ds\nonumber\\
&\qquad\leq \|\nabla\Delta u(0)\|_{L^2}^2+\|\Delta^2 d(0)\|_{L^2}^2+C T_{*}\leq C,
\end{align*}
which, upon letting $t\to T_{*}$, implies
\begin{equation}\label{H3H4 bound}
\begin{aligned}
&\sup_{0\leq t<T_{*}}\Bigl(\|\nabla\Delta u(t)\|_{L^2}^2+\|\Delta^2 d(t)\|_{L^2}^2\Bigr)\\
&\quad+\int_0^{T_{*}}\Bigl(\|\Delta^2 u(t)\|_{L^2}^2+\|\nabla\Delta^2 d(t)\|_{L^2}^2\Bigr)dt\leq C.
\end{aligned}
\end{equation}
Combining the basic, lower-order, and higher-order energy estimates with standard interpolation inequalities, we obtain
\begin{equation*}
\sup_{0\leq t<T_*}
\left(
\|u(t)\|_{H^3}
+\|\nabla d(t)\|_{H^3}
\right)<\infty.
\end{equation*}

Moreover, setting $w=d-\bar d$ and testing the
magnetization equation with $w$, we obtain
\begin{equation*}
\frac{d}{dt}\|w(t)\|_{L^2}^2
\leq C\left(
\|w(t)\|_{L^2}^2
+\|\nabla d(t)\|_{L^2}^2
\right).
\end{equation*}
Since $w(0)\in L^2(\mathbb{R}^3)$, the basic energy
estimate and Gronwall's inequality imply that
\begin{equation*}
\sup_{0\leq t<T_*}
\|d(t)-\bar d\|_{L^2}<\infty.
\end{equation*}
Consequently,
\begin{equation*}
\sup_{0\leq t<T_*}
\left(
\|u(t)\|_{H^3}
+\|d(t)-\bar d\|_{H^4}
\right)<\infty.
\end{equation*}
The preceding estimates yield uniform bounds for $u$ in $H^3(\mathbb {R}^3)$ and for $d-\bar d$ in $H^4(\mathbb {R}^3)$ on $[0,T_*)$. By the local existence and uniqueness result in Proposition \ref{local existence}, the strong solution $(u,d)$ can therefore be continued beyond $T_*$, contradicting the maximality of $T_*$.
\smallbreak

We emphasize that the preceding argument applies to all three blow-up criteria once the time integrability of the coefficient $\mathcal{Y}(t)$, as stated in \eqref{coefficient integrable}, has been established. Since this property has been verified under the respective assumptions of Theorems \ref{th:P}--\ref{th:d3 P}, the continuation argument completes the proofs of all three theorems.

\section{Proof of Theorem \ref{logarithmic version}}
We first present the proof of the logarithmic refinement of Theorem \ref{th:P}  in detail. The corresponding refinements of Theorems \ref{th:grad P} and \ref{th:d3 P} are established by similar arguments, with the necessary modifications given at the end of this section.
\smallbreak

Suppose, for contradiction, that \eqref{th:P log eq} fails.  Then there exists $M_0>0$ such that
\begin{equation}\label{log condition}
\int_0^{T_{*}}\frac{\mathcal X(t)^{\kappa_1}+\|\nabla d(t)\|_{\dot {B}^0_{\infty,\infty}}^2}{1+\ln\bigl(e+\|\nabla d(t)\|_{L^4}\bigr)}\,dt\leq M_0.
\end{equation}
We recall the energy inequality \eqref{Et} derived in Steps 1 and 2 of Section 3 with $\mathcal Y(t)=\mathcal X(t)^{\kappa_1}$,
\begin{equation}\label{Et log}
\frac{d}{dt}E(t)\leq C\Bigl(1+\mathcal X(t)^{\kappa_1}+\|\nabla d(t)\|_{\dot {B}^0_{\infty,\infty}}^2\Bigr)\bigl(E(t)+1\bigr).
\end{equation}
Since $\|\nabla d(t)\|_{L^4}^4\leq E(t)$ by the definition of $E(t)$, and
$\|\nabla d(t)\|_{L^4}\leq1+E(t)$,
\begin{equation}\label{log relation}
1+\ln\bigl(e+\|\nabla d(t)\|_{L^4}\bigr)\leq C\Bigl(1+\ln\bigl(e+E(t)\bigr)\Bigr).
\end{equation}
Consequently, combining \eqref{Et log} with \eqref{log relation} and using
$1\leq1+\ln(e+E(t))$, we obtain
\begin{equation}\label{Et log a}
\frac{d}{dt}E(t)\leq C\Bigl(1+\frac{\mathcal X(t)^{\kappa_1}+\|\nabla d(t)\|_{\dot {B}^0_{\infty,\infty}}^2}{1+\ln\bigl(e+\|\nabla d(t)\|_{L^4}\bigr)}\Bigr)
\Bigl(1+\ln\bigl(e+E(t)\bigr)\Bigr)\bigl(E(t)+1\bigr).
\end{equation}
Dividing \eqref{Et log a} by $e+E(t)$ and using $\frac{E(t)+1}{e+E(t)}\leq1$,
we arrive at
\begin{equation}\label{log E}
\frac{d}{dt}\ln\bigl(e+E(t)\bigr)
\leq C\Bigl(1+\frac{\mathcal X(t)^{\kappa_1}+\|\nabla d(t)\|_{\dot {B}^0_{\infty,\infty}}^2}{1+\ln\bigl(e+\|\nabla d(t)\|_{L^4}\bigr)}\Bigr)
\Bigl(1+\ln\bigl(e+E(t)\bigr)\Bigr).
\end{equation}
Applying Gronwall's inequality to $1+\ln(e+E(t))$ in \eqref{log E} on
$[0,t]$ for any $0<t<T_{*}$ and using \eqref{log condition}, we get
\begin{equation}\label{log E bound}
1+\ln\bigl(e+E(t)\bigr)
\leq\Bigl(1+\ln\bigl(e+E(0)\bigr)\Bigr)
\exp\Bigl\{C\int_0^t\Bigl(1+\frac{\mathcal X(s)^{\kappa_1}+\|\nabla d(s)\|_{\dot {B}^0_{\infty,\infty}}^2}{1+\ln\bigl(e+\|\nabla d(s)\|_{L^4}\bigr)}\Bigr)ds\Bigr\}\leq C,
\end{equation}
where the last inequality follows from \eqref{log condition} and $T_{*}<+\infty$,
since $E(0)<+\infty$. Consequently, we recover the uniform lower-order estimate:
\begin{equation}\label{L4H2 bound log}
\sup_{0\leq t<T_{*}}\Bigl(\|u(t)\|_{L^4}^4+\|\nabla d(t)\|_{L^4}^4+\|\nabla u(t)\|_{L^2}^2+\|\Delta d(t)\|_{L^2}^2\Bigr)\leq C.
\end{equation}

Having established \eqref{L4H2 bound log}, the higher-order estimate follows by the same argument as in Step 3 of Section 3: inserting \eqref{estimate of K_1}--
\eqref{estimate of K_7} into \eqref{l2 bound of nabla delta u and delta^2 d} and using \eqref{L4H2 bound log} to bound all lower-order terms uniformly, we arrive at \eqref{H3H4 closed}, which upon integration over $[0,t]$ and letting $t\to T_{*}$ gives \eqref{H3H4 bound}. Combining \eqref{basic energy}, \eqref{L4H2 bound log} and \eqref{H3H4 bound} with the interpolation inequalities
\begin{equation*}
\|\Delta u\|_{L^2}\leq C\|\nabla u\|_{L^2}^{\frac{1}{2}}\|\nabla\Delta u\|_{L^2}^{\frac{1}{2}},\qquad
\|\nabla\Delta d\|_{L^2}\leq C\|\Delta d\|_{L^2}^{\frac{1}{2}}\|\Delta^2 d\|_{L^2}^{\frac{1}{2}},
\end{equation*}
and using $|d|=1$, we obtain
\begin{equation*}
\sup_{0\leq t<T_{*}}\bigl(\|u(t)\|_{H^3}+\|d(t)-\bar{d}\|_{H^4}\bigr)\leq C,
\end{equation*}
which, by the local continuation theory, contradicts the maximality of $T_{*}$. This completes the proof of the logarithmic version of Theorem \ref{th:P}.
\smallbreak

\noindent\textbf{Theorem \ref{th:grad P}.}
The proof is identical, with $\mathcal X(t)=\bigl\|\bigl\|\|\nabla P(\cdot,t)\|_{L^{p}_{x_1}}\bigr\|_{L^{q}_{x_2}}\bigr\|_{L^{r}_{x_3}}$
and $\kappa_1$ replaced by $\kappa_2$; in \eqref{Et log} the coefficient $\mathcal Y(t)=\mathcal X(t)^{\kappa_2}$ enters by the second case of
\eqref{L4 closed unabsorbed}.
\smallbreak

\noindent\textbf{Theorem \ref{th:d3 P}, non-endpoint case $\frac{3}{k}<\gamma\leq\alpha<\frac{1}{k-2}$.}
Here
$\mathcal Y(t)=\|u\|_{L^{\bar p}}^{\bar q}+\|\nabla d\|_{L^{\bar p}}^{\bar q}
+\bigl\|\bigl\|\partial_3P(\cdot,t)\bigr\|_{L^{\gamma}_{x_3}}\bigr\|_{L^{\alpha}_{x_1x_2}}^{\kappa_3}$,
with $\bar p,\bar q$ as in Lemma \ref{lemma:I1}\,(c) and
$\mathcal X(t)=\bigl\|\bigl\|\partial_3P(\cdot,t)\bigr\|_{L^{\gamma}_{x_3}}\bigr\|_{L^{\alpha}_{x_1x_2}}$.
By the Gagliardo--Nirenberg inequality and \eqref{basic energy},
\begin{equation}\label{u lower log}
\|u\|_{L^{\bar p}}^{\bar q}\leq C\|\nabla u\|_{L^2}^2,
\end{equation}
while \eqref{grad d Lbarp closed} gives
\begin{equation}\label{grad d lower log}
\|\nabla d\|_{L^{\bar p}}^{\bar q}\le C\|\Delta d\|_{L^2}^2
=C\bigl(\|d\times\Delta d\|_{L^2}^2+\|\nabla d\|_{L^4}^4\bigr).
\end{equation}
Substituting the expression for $\mathcal{Y}(t)$ into \eqref{Et} and applying the logarithmic estimate \eqref{log relation} to the terms involving the magnetization gradient, since $\|\nabla u\|_{L^2}^2$ and $\|d\times\Delta d\|_{L^2}^2$ are both integrable in time by virtue of the basic energy estimate \eqref{basic energy}, we obtain the following differential inequality
\begin{equation}\label{Et d3 log}
\frac{d}{dt}\ln\bigl(e+E(t)\bigr)
\leq C\Bigl(1+\frac{\mathcal X(t)^{\kappa_3}+\|\nabla d\|_{\dot B^0_{\infty,\infty}}^2+\|\nabla d\|_{L^4}^4}{1+\ln\bigl(e+\|\nabla d\|_{L^4}\bigr)}
+\|\nabla u\|_{L^2}^2+\|d\times\Delta d\|_{L^2}^2\Bigr)\Bigl(1+\ln\bigl(e+E(t)\bigr)\Bigr).
\end{equation}
Gronwall's inequality together with the contradiction assumption $\int_0^{T_{*}}\frac{\mathcal X^{\kappa_3}+\|\nabla d\|_{\dot B^0_{\infty,\infty}}^2+\|\nabla d\|_{L^4}^4}{1+\ln(e+\|\nabla d\|_{L^4})}dt\leq M_0$ and \eqref{Et d3 log} yields \eqref{L4H2 bound log}. The remainder of the proof follows as above.
\smallskip

\noindent\textbf{Theorem \ref{th:endpoint log}, endpoint case.}
We argue by contradiction. Suppose that there exists $M_0>0$ such that
\begin{equation}\label{endpoint log contradiction}
\operatorname*{ess\,sup}_{0<t<T_{*}}\Bigl\|\bigl\|\partial_3P(\cdot,t)\bigr\|_{L^{3/k}_{x_3}}\Bigr\|_{L^{3/k}_{x_1x_2}}\leq M_0
\end{equation}
and
\begin{equation}\label{endpoint log contradiction 2}
\int_0^{T_{*}}\frac{\|\nabla d(\cdot,t)\|_{\dot {B}^0_{\infty,\infty}}^2+\|\nabla d(\cdot,t)\|_{L^4}^4}{1+\ln\bigl(e+\|\nabla d(\cdot,t)\|_{L^4}\bigr)}\,dt\leq M_0.
\end{equation}
In the endpoint case $\gamma=\alpha=\frac{3}{k}$,  the definition of $\mathcal Y(t)$ following \eqref{L4 closed unabsorbed} yields
\begin{equation}\label{endpoint Y}
\mathcal Y(t)=\bigl(\|\nabla u(t)\|_{L^2}^2+\|\Delta d(t)\|_{L^2}^2\bigr)
\Bigl\|\bigl\|\partial_3P(\cdot,t)\bigr\|_{L^{3/k}_{x_3}}\Bigr\|_{L^{3/k}_{x_1x_2}}^{\frac{1}{3-k}},
\end{equation}
and \eqref{endpoint log contradiction} yields
\begin{equation}\label{endpoint Y bound}
\mathcal Y(t)\leq M_0^{\frac{1}{3-k}}\Bigl(\|\nabla u\|_{L^2}^2+\|d\times\Delta d\|_{L^2}^2+\|\nabla d\|_{L^4}^4\Bigr), \qquad\text{for a.e. }t\in(0,T_{*}).
\end{equation}
Substituting \eqref{endpoint Y bound} into \eqref{Et} and arguing as in \eqref{Et log a}--\eqref{log E}, we obtain
\begin{align}\label{Et endpoint}
\frac{d}{dt}\ln\bigl(e+E(t)\bigr)
&\leq C\Bigl(1+\frac{\|\nabla d\|_{\dot B^0_{\infty,\infty}}^2+\|\nabla d\|_{L^4}^4}{1+\ln\bigl(e+\|\nabla d\|_{L^4}\bigr)}
+M_0^{\frac{1}{3-k}}\bigl(\|\nabla u(t)\|_{L^2}^2+\|d\times\Delta d(t)\|_{L^2}^2\bigr)\Bigr)\nonumber\\
&\quad\times\Bigl(1+\ln\bigl(e+E(t)\bigr)\Bigr).
\end{align}
By the contradiction assumption \eqref{endpoint log contradiction 2}  and the basic energy estimate \eqref{basic energy}, the coefficient of  $1+\ln(e+E(t))$ on the right-hand side of the resulting differential inequality is integrable on $(0,T_{*})$. An application of Gronwall's inequality therefore yields \eqref{L4H2 bound log}. The higher-order estimates follow from the argument presented in Step 3 of Section 3. Consequently, the strong solution can be continued beyond $T_{*}$, contradicting its maximality. This completes the proof of Theorem \ref{th:endpoint log}.
\bigskip

\noindent \textbf{Acknowledgements.}
This work was partially supported by the National Natural Science Foundation of China (Grant No. 12361034), the Natural Science Foundation of Shaanxi Province (Grant No. 2026JC-YBMS-0014) and the Foundation of Baoji University of Arts and Sciences (Grant No. 209040020).
\vskip.2cm

\noindent \textbf{Author contributions.} H. L. and J. Z. wrote the manuscript. Both authors reviewed the manuscript.
\vskip.2cm

\noindent \textbf{Data Availability Statement.} No datasets were generated or analyzed during the current study.
\vskip.2cm

\noindent \textbf{Conflict of interest.} The authors declare that they have no conflicts of interest.
\vskip.2cm



\begin{thebibliography}{100}
\setlength{\itemsep}{-2mm}

\bibitem{BCD11} H. Bahouri, J.-Y. Chemin, R. Danchin, \textit{Fourier Analysis and Nonlinear Partial Differential Equations}, Grundlehren der mathematischen Wissenschaften, vol. 343. Springer, Berlin, 2011.

\bibitem{BKM84} J. T. Beale, T. Kato, A. Majda, Remarks on breakdown of smooth solutions for the 3D Euler equations, Commun. Math. Phys., 94(1) (1984), 61--66.

\bibitem{CDG98} Y. Chen, S. Ding, B. Guo, Partial regularity for two dimensional Landau--Lifshitz equations, Acta Mathematica Sinica, 14(3) (1998), 423--432.

\bibitem{CQ26} B. Chen, Z. Qiu, Global existence of weak solutions for Landau--Lifshitz equation with helical derivatives, arXiv:2604.05340.



\bibitem{DZ20} N. Duan, X. Zhao, On global well-posedness to 3D Navier--Stokes--Landau--Lifshitz equations, AIMS Math., 5(6) (2020), 6457--6463.

\bibitem{E62} J. Ericksen, Hydrostatic theory of liquid crystals, Arch. Rational Mech. Anal., 9(1) (1962), 371--378.

\bibitem{ESS03} L. Escauriaza, G. Seregin, V. \v{S}ver\'{a}k, $L_{3,\infty}$-solutions of Navier--Stokes equations and backward uniqueness, Uspekhi Mat. Nauk., 58 (2003), 3--44.

\bibitem{FGG10} J. Fan, H. Gao, B. Guo, Regularity criteria for the Navier--Stokes--Landau--Lifshitz system, J. Math. Anal. Appl., 363(1) (2010), 29--37.


\bibitem{FFRS21} A. Fiorenza, M. R. Formica, T. G. Roskovec, F. Soudsk\'{y}, Detailed proof of classical Gagliardo--Nirenberg interpolation inequality with historical remarks, Zeitschrift f\"{u}r Analysis und ihre Anwendungen, 40(2) (2021), 217--236.

\bibitem{G86} Y. Giga, Solutions for semilinear parabolic equations in $L^{p}$ and regularity of weak solutions of the Navier--Stokes system, J. Differential Equations, 61 (1986), 186--212.

\bibitem{G55} T. L. Gilbert, A Lagrangian formulation of the gyromagnetic equation of the magnetization field, Phys. Rev., 100 (1955), 1243.

\bibitem{GH93} B. Guo, M. Hong, The Landau--Lifshitz equation of the ferromagnetic spin chain and harmonic maps, Calc. Var. Partial Differential Equations, 1(3) (1993), 311--334.

\bibitem{HW12} T. Huang, C. Wang, Blow up criterion for nematic liquid crystal flows, Comm. Partial Differential Equations, 37(5) (2012), 875--884.

\bibitem{HWYQ24} G. Huang, G. Wang, T. Ye, Z. Qiu, Local existence and uniqueness of the incompressible Navier--Stokes--Landau--Lifshitz equations with the Dzyaloshinskii--Moriya interaction and $V$-flow term, J. Guangzhou University (Natural Science Edition), 23(3) (2024), 44--57.

\bibitem{KP88} T. Kato, G. Ponce, Commutator estimates and the Euler and Navier--Stokes equations, Comm. Pure Appl. Math., 41(7) (1988), 891--907.


\bibitem{KMV19} S. Komineas, C. Melcher, S. Venakides, Traveling domain walls in chiral ferromagnets, Nonlinearity, 32(7) (2019), 2392--2412.

\bibitem{KP15} S. Komineas, N. Papanicolaou, Skyrmion dynamics in chiral ferromagnets, Phys. Rev. B, 92(6) (2015), 064412.

\bibitem{KOT02} H. Kozono, T. Ogawa, Y. Taniuchi, The critical Sobolev inequalities in Besov spaces and regularity criterion to some semi-linear evolution equations, Math. Z., 242(2) (2002), 251--278.

\bibitem{KT00} H. Kozono, Y. Taniuchi, Bilinear estimates in $\mathrm{BMO}$ and the Navier--Stokes equations, Math. Z., 235(1) (2000), 173--194.


\bibitem{LL35} L. Landau, E. Lifshitz, On the theory of the dispersion of magnetic permeability in ferromagnetic bodies, Phys. Z. Sowjetunion, 8(153) (1935), 101--114.

\bibitem{L02} P. G. Lemari\'{e}-Rieusset, \textit{Recent developments in the Navier--Stokes problem}, Chapman and Hall/CRC, 2002.

\bibitem{L34} J. Leray, Sur le mouvement d'un liquide visqueux emplissant l'espace, Acta Math., 63 (1934), 193--248.

\bibitem{L79} F. Leslie, Theory of flow phenomenon in liquid crystals, The theory of liquid crystals, 4 (1979), 1--81.

\bibitem{LY20} Q. Li, B. Yuan, Blow-up criterion for the 3D nematic liquid crystal flows via one velocity and vorticity components and molecular orientations, AIMS Math., 5 (2020), 619--628.

\bibitem{L89} F. Lin, Nonlinear theory of defects in nematic liquid crystals; phase transition and flow phenomena, Comm. Pure Appl. Math., 42 (1989), 789--814.


\bibitem{L15} Q. Liu, On blow-up criteria for the 3D nematic liquid crystal flows, The IMA Journal of Applied Mathematics, 80(6) (2015), 1855--1870.



\bibitem{LW18} Q. Liu, P. Wang, The 3D nematic liquid crystal equations with blow-up criteria in terms of pressure, Nonlinear Analysis: Real World Applications, 40 (2018), 290--306.



\bibitem{LZ14} Q. Liu, J. Zhao, Logarithmically improved blow-up criteria for the nematic liquid crystal flows, Nonlinear Analysis: Real World Applications, 16 (2014), 178--190.


\bibitem{LZ261} H. Lu, J. Zhao, BKM type blow-up criteria for 3D incompressible Navier--Stokes--Landau--Lifshitz system with Dzyaloshinskii--Moriya interaction and $V$-flow, Journal of Analysis, 34(6) (2026), 3839--3863.

\bibitem{LZ262} H. Lu, J. Zhao, Logarithmically improved blow-up criteria for 3D incompressible Navier--Stokes--Landau--Lifshitz system with Dzyaloshinskii--Moriya interaction and $V$-flow, arXiv:2612.05588.

\bibitem{M12} C. Melcher, Global solvability of the Cauchy problem for the Landau--Lifshitz--Gilbert equation in higher dimensions, Indiana Univ. Math. J., 61(3) (2012), 1175--1200.

\bibitem{N59} L. Nirenberg, On elliptic partial differential equations, Annali della Scuola Normale Superiore di Pisa, Classe di Scienze, 13(2) (1959), 115--162.

\bibitem{P59} G. Prodi, Un teorema di unicit\`{a} per le equazioni di Navier--Stokes, Ann. Math. Pura Appl., 48 (1959), 173--182.

\bibitem{QCW25} Z. Qiu, J. Chen, G. Wang, Very regular solution to Landau--Lifshitz--Gilbert equation with Dzyaloshinskii--Moriya interaction term and $V$-flow term, Acta Math. Appl. Sin. Engl. Ser., (2025).

\bibitem{QDW25} Z. Qiu, H. Deng, G. Wang, On blow up criteria for incompressible Navier--Stokes--Landau--Lifshitz system with Dzyaloshinskii--Moriya interaction and $V$-flow, Math. Methods Appl. Sci., 48(15) (2025), 14074--14089.

\bibitem{QDW26} Z. Qiu, H. Deng, G. Wang, Regularity criteria in terms of pressure for 3D incompressible Navier--Stokes--Landau--Lifshitz system,  Z. Angew. Math. Mech., 106(9) (2026).

\bibitem{QW23} Z. Qiu, G. Wang, A blowup criterion for nonhomogeneous incompressible Navier--Stokes--Landau--Lifshitz system in 2-D, Math. Methods Appl. Sci., 46(2) (2023), 2500--2516.

\bibitem{QW24} Z. Qiu, G. Wang, Blow up criteria for three-dimensional incompressible Navier--Stokes--Landau--Lifshitz system in the whole space, J. Math. Anal. Appl., 536(1) (2024), 128222.

\bibitem{QW25} Z. Qiu, G. Wang, Serrin-type blow-up criteria for 2D incompressible Navier--Stokes--Landau--Lifshitz system, Acta Mathematica Scientia, 45(3) (2025), 1063--1077.


\bibitem{Serrin62} J. Serrin, On the interior regularity of weak solutions of the Navier--Stokes equations, Arch. Rational Mech. Anal., 9(1) (1962), 187--195.

\bibitem{S07} M. Struwe, On a Serrin-type regularity criterion for the Navier--Stokes equations in terms of the pressure, J. Math. Fluid Mech., 9 (2007), 235--242.

\bibitem{V85} A. Visintin, On Landau--Lifshitz equations for ferromagnetism, Japan J. Appl. Math., 2(1) (1985), 69--84.

\bibitem{WG17} G. Wang, B. Guo, Existence and uniqueness of the weak solution to the incompressible Navier--Stokes--Landau--Lifshitz model in 2-dimension, Acta Mathematica Scientia, 37(5) (2017), 1361--1372.

\bibitem{WG24} G. Wang, B. Guo, Global existence of smooth solutions for the incompressible Landau--Lifshitz--Gilbert flow with Dzyaloshinskii--Moriya interaction in two-dimensional torus and $\mathbb{R}^2$, Math. Methods Appl. Sci., 47(7) (2024), 5848--5878.

\bibitem{WMW22} R. Wang, Q. Mu, Y. Wang, Q. Li, Two logarithmically improved regularity criteria for the 3D nematic liquid crystal flows, Hindawi J. Math., 2022 (2022), 4454497.

\bibitem{WYZ25} G. Wang, H. Yang, J. Zhang, Global existence of smooth solutions to the incompressible 2D Navier--Stokes--Landau--Lifshitz equations with the Dzyaloshinskii--Moriya interaction and $V$-flow term, Contemporary Mathematics, 6(2) (2025), 1803--1852.

\bibitem{WLY18} R. Wei, Y. Li, Z. Yao, Decay rates of higher-order norms of solutions to the Navier--Stokes--Landau--Lifshitz system, Appl. Math. Mech., 39(10) (2018), 1499--1528.


\bibitem{YW17} B. Yuan, C. Wei, BKM's criterion for the 3D nematic liquid crystal flows in Besov spaces of negative regular index, J. Nonlinear Sci. Appl., 10 (2017), 3030--3037.


\bibitem{ZLY16} X. Zhai, Y. Li, W. Yan, Global solutions to the Navier--Stokes--Landau--Lifshitz system, Math. Nachr., 289(2--3) (2016), 377--388.

\bibitem{ZLL15} J. Zhao, Q. Liu, Y. Li, Logarithmically improved blow-up criterion for the nematic liquid crystal system with zero viscosity, Ann. Mat. Pura. Appl., 194 (2015), 1245--1258.


\end{thebibliography}
\end{document}